\documentclass[12pt,reqno]{amsart}

\usepackage[colorlinks,linkcolor=black,citecolor=black]{hyperref}
\usepackage{amssymb}
\usepackage{mathrsfs}
\usepackage[all,cmtip]{xy}
\usepackage{cite}
\usepackage{tikz}
\usepackage{newlfont}

\theoremstyle{plain}
\newtheorem{thm}{Theorem}[section]
\newtheorem{cor}[thm]{Corollary}
\newtheorem{lem}[thm]{Lemma}
\newtheorem{prop}[thm]{Proposition}

\newtheorem{rem}[thm]{Remark}
\theoremstyle{definition}
\newtheorem{defi}[thm]{Definition}
\numberwithin{equation}{section}
\allowdisplaybreaks

\newcommand{\cB}{\mathcal B}
\newcommand{\cQ}{\mathcal Q}
\newcommand{\cK}{\mathcal K}
\newcommand{\K}{\mathfrak K}
\newcommand{\C}{\mathbb C}
\newcommand{\D}{\mathbb D}
\newcommand{\T}{\mathbb T}
\newcommand{\Q}{\mathcal Q}

\newcommand{\Lc}{\mathcal{L}}

\newcommand{\E}{\mathbb{E}}
\newcommand{\N}{\mathbb{N}}

\newcommand{\M}{\mathcal M}

\newcommand{\ran}{\operatorname{ran}}

\newcommand{\Dout}{\Delta_T}
\newcommand{\Din}{\Delta_{T^*}}

\newcommand{\B}{\mathcal{B}}

\newcommand{\ip}[2]{\langle #1,#2\rangle}

\newcommand{\adj}{\operatorname{adj}}
\newcommand{\ord}{\operatorname{ord}}

\newcommand{\norm}[1]{\left\lVert #1\right\rVert}
\newcommand{\abs}[1]{\left\lvert #1\right\rvert}
\newcommand{\inner}[2]{\left\langle #1,#2\right\rangle}

\newcommand{\codim}{\operatorname{codim}}

\def\sqr#1#2{{\vcenter{\vbox{\hrule height.#2pt
              \hbox{\vrule width.#2pt height#1pt \kern#1pt \vrule
width.#2pt}
              \hrule height.#2pt}}}}
\def\3n{\negthinspace \negthinspace \negthinspace }
\def\2n{\negthinspace \negthinspace }
\def\1n{\negthinspace }

\def\be{\begin{equation}}
\def\bel{\begin{equation}\label}
\def\ee{\end{equation}}
\def\bea{\begin{eqnarray}}
\def\eea{\end{eqnarray}}
\def\bt{\begin{theorem}}
\def\et{\end{theorem}}
\def\bc{\begin{corollary}}
\def\ec{\end{corollary}}
\def\bl{\begin{lemma}}
\def\el{\end{lemma}}
\def\bp{\begin{proposition}}
\def\ep{\end{proposition}}
\def\br{\begin{remark}}
\def\er{\end{remark}}
\def\ba{\begin{array}}
\def\ea{\end{array}}
\def\bd{\begin{definition}}
\def\ed{\end{definition}}

\newcommand{\Hol}{\mathrm{Hol~}}
\newcommand{\Id}{\mathrm{Id}}

\newcommand{\rank}{\mathrm{rank}}

\newcommand{\card}{\mathrm{card~}}

\newcommand{\coker}{\mathrm{coker~}}

\title[Essential normality of quotient Hardy  modules over the bidisk]{Essential normality of quotient modules over the bidisk and  sub-distinguished variety}
\author{Kunyu Guo}
\address{Kunyu Guo: School of Mathematical Sciences, Fudan University, Shanghai, 200433, China}
\email{kyguo@fudan.edu.cn}

\author{Penghui Wang}
\address{Penghui Wang: School of Mathematics, Shandong University, Jinan, 250100, China}
\email{phwang@sdu.edu.cn}

\author{Zeyou Zhu}
\address{Zeyou Zhu: School of Mathematical Sciences, Fudan University, Shanghai, 200433, China}
\email{zhuzeyou@fudan.edu.cn}
\thanks{This work is partially supported by the National Key R\&D Program of China (Grant No.~\mbox{2024YFA1013400}) and the National Natural Science Foundation of China (Grant Nos.~12231005, ~12271298 and 12671156).}

\begin{document}

\begin{abstract}

In the present paper, we  give a complete characterization of the essential normality of algebraic quotient modules of  $H^2(\mathbb D^2)$, and hence  solve the bidisk-version of Arveson-Douglas conjecture. Precisely, let \(I\) be a nonzero ideal of \(\mathbb C[z,w]\), and put \(q_I=GCD(I)\). We prove that, if \([q_I]^\perp\) is infinite-dimensional, then \([I]^\perp\) is essentially normal if and only if the contracted part of \(q_I\) is sub-distinguished. Moreover, we also focus on distinguished quotient modules of $H^2(\mathbb D^2)\otimes \mathbb C^N$. It is shown  that all  distinguished quotient modules of $H^2(\mathbb D^2)\otimes \mathbb C^N$ are $(1,\infty)$-essentially normal. In fact, for a distinguished quotient module,  we obtain the following estimate of singular values of commutator
$$
s_n\!\left([S_{f}^*,S_g]\right)
=O(n^{-1}),
$$
Finally, using BDF theory and the normalization maps of the irreducible curve components, we compute the analytic \(K\)-homology class associated with each distinguished principal quotient module.
\end{abstract}
\maketitle

\section{Introduction}

Algebraic varieties are central objects in algebraic geometry. For an ideal \(I\) of the polynomial ring \(\C[z_1,\dots,z_d]\), its algebraic zero variety is defined by
\[
Z(I)=\{(z_1,\dots,z_d)\in\C^d:\ p(z_1,\dots,z_d)=0,\ \forall p\in I\}.
\]
A subset \(V\) of the unit polydisc \(\D^d\) is called an algebraic subvariety of \(\D^d\) if there is an ideal \(I\subset\C[z_1,\dots,z_d]\) such that \(V=Z(I)\cap\D^d\). A particularly important class of varieties, the distinguished varieties,  was introduced by Agler and M\textsuperscript{c}Carthy \cite{AglerMcCarthy2005}. A nonempty algebraic variety $V$ of $\mathbb C^2$ is called a distinguished variety  if there is a polynomial $p$ such that $V=\{(z,w)\in \mathbb C^2;\, p(z,w)=0\}$ and such that
\[
\partial V=\overline{V}\cap\partial\mathbb D^2\subset  \T^2.
\]
A polynomial $p$ is called a distinguished polynomial if each algebraic component of  $Z(p)$ intersects with $\mathbb D^2$, and $Z(p)\cap \mathbb D^2$ is a distinguished variety.
Agler and M\textsuperscript{c}Carthy \cite{AglerMcCarthy2005} characterized distinguished varieties by rational matrix-valued inner functions. 
Distinguished varieties play a fundamental role in Ando's inequality, Pick interpolation, and Hilbert module theory; see
\cite{AglerMcCarthy2005,BhattacharyyaKumarSau2022,DasSarkarSarkar2017,JuryKneseMcCullough2012,Knese2010,PalShalit2014,DasSarkar2017,Vegulla2007}
and the references therein.

Recently, it is interesting to find that distinguished varieties are closely related to essential normality of quotient modules in $H^2(\mathbb D^2)$, the Hardy space over the bidisk. Recall that given  a  tuple \(\mathbf T=(T_1,\dots,T_d)\) of commuting operators on a Hilbert space \(H\), by using Douglas and Paulsen's Language,  \(H\) can be seen as  a Hilbert module over \(\C[z_1,\dots,z_d]\) \cite{DouglasPaulsen,ChenGuo} with the natural module action
\[
p\cdot x=p(T_1,\dots,T_d)x,\text{ for } p\in\C[z_1,\dots,z_d],\ x\in H.
\]
Motivated by BDF theory \cite{BrownDouglasFillmore1977}, a fundamental problem in Hilbert module theory is to study the essential commutativity of the \(C^*\)-algebra \(C^*(\mathbf T)\) generated by \(\{\Id_H,T_1,\dots,T_d\}\cup \mathcal K(H)\), where $\mathcal K(H)$ is the ideal of compact operators. In this case, \(H\) is said to be essentially normal.  One example is  the Drury--Arveson module  \(H_d^2\) over the unit ball in \(\C^d\), with the module action given by coordinate multiplication operators $\{M_{z_1}, \cdots, M_{z_d}\}$.  Arveson \cite{Arveson2002} conjectured that all  graded submodules  of  \(H_d^2\otimes\C^N\)  are essentially normal. This conjecture has been intensively studied; substantial progress has been  made in \cite{Arveson2002,Arveson2007,Guo2004,GuoWang2008,DouglasMisra1993,Douglas2006,Douglas2008,DouglasTangYu2016,DouglasWang2011,DouglasWang2017,WangXia2021,KennedyShalit2015,Shalit2011}, and references therein.

For $d\geq 2$, every nonzero submodule of $H^2(\mathbb D^d)$ fails to be essentially normal. Douglas and Misra \cite{DouglasMisra1993} initiated the study of quotient Hardy modules in this setting.  Such a problem is called the polydisc version of Arveson-Douglas conjecture.  Let
\[
H^2(\D^d)=\left\{f\in\Hol(\D^d):
\|f\|^2=\sup_{0\le r<1}\int_{\T^d}|f(rz)|^2\,dm(z)<\infty\right\}
\]
be the Hardy space over the polydisc, where \(dm\) is the normalized Haar measure on $d$-torus \(\T^d\). For an ideal \(I\subset\C[z_1,\dots,z_d]\), denote by \([I]\) the submodule of \(H^2(\D^d)\) generated by \(I\), and by \(\Q_I=[I]^\perp\) the associated quotient module, in particular $\Q_q=[q]^\perp$. As usual, for any polynomial $p$, 
$$
S_p=P_{\Q_I}M_p|_{\Q_I}.
$$

 For (quasi-)homogeneous ideals, the essential normality of quotient modules was completely characterized by Guo and Wang \cite{GuoWang2007,GuoWang2012} and Wang and Zhao \cite{WangZhao2018IEOT,WangZhao2018AM,WangZhao2019}, respectively. In particular, if \(Z(I)\cap\partial\D^d\subset\T^d\), then the quotient module \([I]^\perp\) is essentially normal. For the non-homogeneous case, Clark \cite{Clark1988} proved that for two finite Blaschke products \(\eta_1,\eta_2\) on \(\D\), the quotient module
$[\eta_1(z)-\eta_2(w)]^\perp$
is essentially normal, and later,  Wang \cite{Wang2014} proved that for nonconstant inner functions $\eta_1, \eta_2$, $[\eta_1(z)-\eta_2(w)]^\perp$ is essentially normal only if both $\eta_1$ and $\eta_2$ are finite Blaschke products. Now, for \(\alpha>-1\), define the weighted Bergman module
\[
\mathcal A_\alpha(\D^d)
=\left\{f\in\Hol(\D^d):
\|f\|_\alpha^2={c_\alpha\over \pi^d}\int_{\D^d}|f(z)|^2
\prod_{i=1}^d(1-|z_i|^2)^\alpha\,dV_d(z)<\infty\right\},
\]
where $dV_d$ is the  volume measure on $\mathbb D^d$, and set \(\mathcal A_{-1}(\D^d)=H^2(\D^d)\). Guo, Wang and Zhao \cite{GuoWangZhao2023} proved that for an algebraic subvariety \(V\subset\D^2\) with radical ideal \(I_V\), \(V\) is distinguished if and only if the quotient module \([I_V^2]_\alpha^\perp\) is essentially normal for some \(\alpha\ge -1\).  This gives a Hilbert-module characterization of distinguished varieties in the weighted Bergman setting and shows that, under a rank condition on the weight, distinguished quotient modules are quantitatively essentially normal.
Very recently, Guo and Zhao \cite[Theorem~1.1]{GuoZhao2026} obtained the essential normality of the quotient module $[I]_\alpha^\perp$ in $\mathcal A_\alpha(\D^d)$ for integers $\alpha\geq -1$, provided that $I$ is a radical distinguished ideal with regular zeros along $\partial\D^d$.

The present paper continues this line of investigation in the Hardy space over the bidisk. Following Guo and Yang \cite[Proof of Theorem 4.6]{GuoYang2004}, for any nonzero ideal $I\subset \mathbb C[z,w]$, set  $q=\mathrm{GCD}\{h: h\in I\}$, and let $I=q L$, then $L$ is of finite codimension in $\mathbb C[z,w]$, and hence $\dim \Q_I/\Q_q<\infty$.  It follows that $\Q_I$ and $\Q_q$ have the same ($p$-)essential normality.  When a polynomial $q$ has no zeros in $\mathbb D^2$,  $[q]=H^2(\mathbb D^2)$ by \cite[Proposition~2.2.13]{ChenGuo}, and hence we only need to focus on those polynomial $q$ with $Z(q)\cap \mathbb D^2\ne\emptyset$. Since  any polynomial $q\in\mathbb C[z,w]$ with $Z(q)\cap \mathbb D^2\ne\emptyset$   can be  decomposed as $q=q_1\cdot q_2$, where $Z(q_1)\cap \mathbb D^2=\emptyset$ and each algebraic component of  $Z(q_2)$ intersects with $\mathbb D^2$, 
we have \([q]=[q_2]\). In what follows, a nonzero polynomial $q$ is called a \emph{\bf contracted polynomial}, if $Z(q)\cap \mathbb D^2\ne\emptyset$, and every algebraic component of \(Z(q)\) meets  with \(\D^2\).  For  a contracted polynomial  $q(z,w)$, we define multiplicity function of $q$  on the circle $\mathbb{T}$ as follows.  For any fixed  $\zeta\in\mathbb T$, consider polynomial  $q(\zeta, w)$ in $w$-variable,
and set  $\ord \big(q(\zeta, \cdot), w_0\big)$ to be the order of $q(\zeta, \cdot)$ at  point $w_0$ if $q(\zeta, w_0)=0$, and  $\ord \big(q(\zeta, \cdot), w_0\big)=0$ if $q(\zeta, w_0)\ne0$. {Let $q$ be a contracted polynomial. For $\zeta\in\mathbb T$, we define the multiplicity function associated with $w$-variable 
\begin{equation}\label{shizi1.1}
\nu_q(\zeta)=
\displaystyle\sum_{w\in\D}\ord\bigl(q(\zeta,\cdot),w\bigr).
%
\end{equation}
Similarly, define $\nu'_{q}(\zeta)$ to be the multiplicity function of $q$ on the variable $z$ for $\zeta\in\mathbb T$.  
It is obvious that a contracted polynomial is distinguished if and only if $\nu_q=\nu'_{q}=0.$

\begin{defi}\label{def:side}
A contracted polynomial \(q\) is called \emph{sub-distinguished} if 
\[
\nu_{q}(\zeta)\le 1,
\text{ and }
\nu'_q(\zeta)\le 1, \text{ for }\zeta\in\T;
\]
furthermore, an algebraic variety $V$ is called sub-distinguished if there is a distinguished polynomial $p$ such that $V=Z(p)$, and in this case $V\cap \mathbb D^2$ is called a \emph{sub-distinguished subvariety} of $\mathbb D^2$.
\end{defi}

{For sub-distinguished polynomials, a simple example is \(q(z,w)=2zw+z+1\).}  In fact, it is not hard to verify that $q$ is irreducible, $Z(q)\cap \mathbb D^2\ne\emptyset$, and 
\begin{eqnarray*}
\nu_q(\zeta)=\left\{\begin{array}{ll}1, & \zeta\not=1\\ \\ 0, & \zeta=1\end{array}\right.,\text{ and } \nu'_q(\zeta)=\left\{\begin{array}{ll}1, & \zeta\not=-1\\ \\ 0, & \zeta=-1\end{array}\right..
\end{eqnarray*}
For an algebraic subvariety $V$ of $\mathbb D^2$, let $\mathcal M_{V}=\{f\in H^2(\mathbb D^2);\, f|_V=0\}$.
Our first main result is the following theorem.

\begin{thm}\label{thm:main1}
Let \(q\) be a contracted polynomial. Then the quotient module \(\Q_q\) is essentially normal if and only if $q$ is a sub-distinguished polynomial. 
\end{thm}

 Theorem 1.2 gives a criterion for arbitrary contracted polynomials, without a homogeneity assumption. Let $V$ be a sub-distinguished subvariety, and let $I_V=\{f\in\mathbb C[z,w]; f|_V=0\}$, then $\mathcal M_V=[I_V]$. As a consequence of Theorem \ref{thm:main1}, $\mathcal M_V$ is essentially normal.  It is worth pointing out that,  even the essential normality of the quotient modules $[f(z)-g(w)]^\perp$, for $f\in\mathbb C[z],\,g\in\mathbb C[w]$,  is unknown before. {Moreover, Theorem \ref{thm:main1} readily yields the result of Guo and Wang~\cite{GuoWang2009}
that, for a rational inner function $\theta$, the quotient
$H^2(\mathbb D^2)\ominus\theta H^2(\mathbb D^2)$ is essentially normal
if and only if $\theta$ has degree at most $(1,1)$.}

{\begin{cor}\label{cor1.3}
Let $V$ be a subvariety of $\mathbb D^2$ with $\dim_{\mathbb C} V=1$. Then \([I_V^2]^\perp\) of $H^2(\mathbb D^2)$ is essentially normal if and only if \(V\) is distinguished, except for finitely many isolated points.
\end{cor}}
\begin{rem}
Let \(V\) be a pure one-dimensional algebraic subvariety of \(\mathbb D^2\). By \cite[Theorem 1.3]{GuoWangZhao2023}, if the quotient module \([I_V^2]_\alpha^\perp\) is essentially normal for some \(\alpha\geq-1\), then \(V\) is distinguished. Conversely, if \(V\) is distinguished and has rank \((m_V,n_V)\), where $$m_V=\max_{\lambda\in\mathbb{D}}\card\{w\in\mathbb{D}:(\lambda,w)\in V\}\text{ and }n_V=\max_{\lambda\in\mathbb{D}}\card\{z\in\mathbb{D}:(z,\lambda)\in V\},$$ the rank estimate in \cite[Theorem 4.3]{GuoWangZhao2023} gives essential normality of \([I_V^2]_\alpha^\perp\) for every integer \(\alpha\geq\max\{m_V,n_V\}-2\). Corollary 1.3 shows that the single choice \(\alpha=-1\) suffices for every such \(V\), regardless of its rank.
\end{rem}

Our second main result gives $(1,\infty)$-essential normality for distinguished principal quotient modules. To continue, we use the following notation for singular values.  {Let \(K\) be a compact operator on a Hilbert space, and let
\(\lambda_1,\lambda_2,\ldots\) be the positive eigenvalues of
\(|K|=\sqrt{K^*K}\), repeated according to multiplicity and arranged in
nonincreasing order.

\begin{thm}\label{thm:scalar}
Let \(q\) be a  distinguished polynomial. Then for every \(f,g\in\C[z,w]\),
\begin{eqnarray}\label{eq1.2}
s_n\!\left([S_{f}^*,S_g]\right)
\le C_{q,f,g}\,n^{-1}.
\end{eqnarray}
Consequently, the quotient module \(\mathcal Q_q\) is \((1,\infty)\)-essentially normal.
\end{thm}
If $q$ is sub-distinguished, the estimation (\ref{eq1.2}) may not be true. In fact, Guo, Wang and Zhang
\cite[Lemma~5.10(ii)]{GuoWangZhang} prove that for $q(z,w)=z(z-w)$, $[S_z,S_z^*]$ is not Hilbert Schmidt, and hence $\Q_q$ is not $(1,\infty)$-essentially normal. 
In the homogeneous distinguished case, Guo, Wang and Zhang
\cite[Theorem~5.2(ii)]{GuoWangZhang} prove by direct calculation that
$\sum_{n=1}^m s_n([S_f^*,S_g])=O(\log m)$.
In \textcolor{black}{\cite[Remark~5.12]{GuoWangZhang}},
they ask whether the same partial-sum estimate holds in the
non-homogeneous distinguished case.
Theorem~\ref{thm:scalar} answers this question. Even in the
quasi-homogeneous distinguished case, it gives the termwise estimate
$s_n([S_f^*,S_g])=O(n^{-1})$, which is stronger than the partial-sum
bound stated in \cite[Theorem~5.2(ii)]{GuoWangZhang} for the homogeneous
case. The method in \cite{GuoWangZhang} relies on the homogeneous
decomposition and does not directly extend to the general
non-homogeneous case.

The following theorem extends the estimate to vector-valued quotient modules. Let $\mathcal I$ be an algebraic submodule of $\C[z,w]\otimes \mathbb C^N$. For $\zeta\in \mathbb C^2$, let $$\mathcal I_\zeta=\{f(\zeta):\,f\in \mathcal I\},$$
which is a subspace of $\mathbb C^N$. To state the vector-valued result, we introduce the full-rank condition.

\begin{defi}\label{def:fullrank}
Let \(N\) be a positive integer. A submodule $\mathcal I\subset C[z,w]
\otimes\mathbb C^N$ is said to  have full rank on \(\partial\D^2\setminus\T^2\), if 
$$
\dim\mathcal I_{\zeta}
=N,\, \forall \zeta\in\partial\D^2\setminus\T^2.
$$
\end{defi}

For any algebraic submodule  $\mathcal I$ of $\mathbb C[z,w]\otimes \mathbb C^N$, since $\mathbb C[z,w]\otimes\mathbb C^N$ is Noetherian, the submodule $\mathcal I$ is finitely generated. Let $F=\{F_1,\cdots, F_s\}$ be a finite generating set. Then for any $\zeta\in\mathbb C^2$,
$$
\mathcal I_{\zeta}=\Big\{\sum\limits_{j=1}^s h_j(\zeta)F_j(\zeta); h_j\in\mathbb C[z,w]\Big\}=\mathrm{span}\{F_1(\zeta),\cdots,F_s(\zeta)\}.
$$
It follows that $\mathcal I$ satisfies the full-rank condition on $\partial\mathbb D^2\setminus \mathbb T^2$ if and only if any generating set satisfies the full-rank condition on $\partial\mathbb D^2\setminus \mathbb T^2$.

An algebraic submodule  \(\mathcal I\) of \(\C[z,w]\otimes\mathbb C^N\) satisfying the full-rank condition on \(\partial\D^2\setminus\T^2\) can be seen as a vector-valued distinguished submodule. This leads to the next definition. An algebraic submodule  \(\mathcal I\) of $\C[z,w]\otimes\mathbb C^N$ is called  \emph{\bf distinguished } if it satisfies the full-rank condition on \(\partial\D^2\setminus\T^2\). For a distinguished submodule $\mathcal I\subset\mathbb C[z,w]\otimes\mathbb C^N$, let $\Q_{\mathcal I}=[\mathcal I]^\perp$ be the quotient module of $H^2(\mathbb{D}^2)\otimes\mathbb C^N$. Set 
$$
S_1=P_{\Q_{\mathcal I}}(M_{z}\otimes I_N)|_{\Q_{\mathcal I}}\text{ and }S_2=P_{\Q_{\mathcal I}}(M_{w}\otimes I_N)|_{\Q_{\mathcal I}}.
$$
{For \(i=1,2\), write \(\Delta_{S_i}=I-S_iS_i^*\) and
\(\Delta_{S_i^*}=I-S_i^*S_i\).}
 We have the following result.

\begin{thm}\label{thm:vector}
Let \(\mathcal I\) be a distinguished algebraic submodule of \(\C[z,w]\otimes\mathbb C^N\). Then
\[
s_n(\Delta_{S_i})+s_n(\Delta_{S_i^*})+s_n([S_i^*,S_j])=O(n^{-1}),\, i,j\in\{1,2\}.
\]
Consequently, \(\Q_{\mathcal I}\) is \((1,\infty)\)-essentially normal.
\end{thm}

Let $\mathcal A_p$ be the $C^*$-algebra generated by $\{I_{\Q_p},S_1,S_2\}$ and the ideal of compact operators $\mathcal K(\Q_p)$ for a  distinguished polynomial $p$. Since $\Q_p$ is essentially normal, by BDF-theory\cite{BrownDouglasFillmore1977}, we have the following short exact sequence
\begin{eqnarray}\label{shortexact}
0\to\mathcal{K}\hookrightarrow \mathcal A_p\to C(\sigma_e(\Q_p))\to 0,
\end{eqnarray}
 which yields a nontrivial class in $K_1(\sigma_e(\Q_p))$ provided that (\ref{shortexact}) is not splitting. 
 
 Let $V$ be a distinguished subvariety of $\mathbb D^2$, $p$ is a  distinguished polynomial such that $V=Z(p)\cap\mathbb D^2$. Based on the essential normality of $\Q_p$, $\sigma_{e}(\Q_p)=\partial V$, {which is a 1-dimensional CW-complex by \cite[proof of Lemma~1.2]{AglerMcCarthy2005}.}
Our next main result gives an explicit geometric formula for elements in the homology group $K_1(\partial V)$. The notation used in the following result will be introduced in Section 7.

\begin{thm}
Let $p$ be a  distinguished polynomial, $X=Z(p)\cap\mathbb T^2$.
Let $e_p\in K_1(X)$ be the $K$-homology element induced by the short exact sequence \eqref{shortexact}.
Then 
\[
e_p=\sum_{k=1}^t m_k\sum_{j=1}^{\ell_k}\bigl(\nu_k|_{\Gamma_{k,j}}\bigr)_*\beta_{k,j}.
\]
\end{thm}

This paper is organized as follows.
Section \ref{sec:prelim} gathers technical preliminaries needed throughout the work. In Section 3, we characterize essential normality of algebraic quotient module. Geometric properties of distinguished polynomials together with key estimations are treated in Section 4. Section 5 is devoted to proving $(1,\infty)$‑essential normality for scalar distinguished quotient modules. In Section 6, we prove the vector-valued Arveson-Douglas conjecture over the bidisk under the full-rank condition for submodules.   Finally, we turn to $K$-homology in Section 7, where the $K$-homology class induced by the BDF short exact sequence is computed and expressed geometrically via the normalization maps of the irreducible curve components.

\section{Preliminaries}\label{sec:prelim}
In this section, we collect and prove some preliminaries used below. 
To continue, we introduce the defect operators used below. Let \(T\) be a contraction on a Hilbert space. The defect operators $\Din$ and $\Dout$ of $T$ are defined to be
$$
\Din=I-T^*T\text{ and } \Dout=I-TT^*.
$$
For the quotient module $\Q_p$, the  defect operators $\Delta_{\Q_p}$ and  $\Delta_{\Q_p^*}$ are defined as follows,
$$
\Delta_{\mathcal Q_p}=I-S_1S_1^*-S_2S_2^*+S_1S_2S_1^*S_2^*,\quad \Delta_{\mathcal Q_p^*}=I-S_1^*S_1-S_2^*S_2+S_1^*S_2^*S_1S_2.
$$
We have the following lemma.
\begin{lem}\label{Lem:defect}
For every nonzero polynomial $p$, consider the quotient module $\mathcal Q_p$, then
\begin{itemize}\label{Lem:Yang}
  \item[(1)](\cite[Theorem 3.6]{Yang1999}) $[S_1^*,S_2]$ is Hilbert-Schmidt;
  \item[(2)](\cite[Theorem 3.4]{Yang2006}) $\Delta_{\mathcal Q_p^*}=I-S_1^*S_1-S_2^*S_2+S_1^*S_2^*S_1S_2$ is Hilbert-Schmidt.
  \item[(3)] $\Delta_{\mathcal Q_p}=I-S_1S_1^*-S_2S_2^*+S_1S_2S_1^*S_2^*$ has rank at most 1. 
\end{itemize}
\end{lem}
\begin{proof}
Since $[M_z,M_w^*]=0$, we have 
\begin{eqnarray*}
\Delta_{\mathcal Q_p}&=&P_{{\mathcal Q}_p} (I-M_zM_z^*-M_wM_w^*+M_zM_wM_z^*M_w^*)P_{\mathcal Q_p}|_{\mathcal Q_p}\\
            &=&P_{{\mathcal Q}_p} (I-M_zM_z^*)(I-M_wM_w^*)P_{{\mathcal Q}_p}|_{\mathcal Q_p}\\
            &=&P_{{\mathcal Q}_p} (1\otimes 1) P_{{\mathcal Q}_p}|_{\mathcal Q_p}\\
            &=&\xi\otimes \xi|_{\mathcal Q_p},
\end{eqnarray*}
where $\xi=P_{{\mathcal Q}_p} 1$.
Hence, $\dim\ran \Delta_{\mathcal Q_p}\leq 1$.
\end{proof}
For the quotient module $\cQ_p$, let $\cB(\cQ_p)$ be the algebra of bounded operators on $\cQ_p$, and the quotient algebra $\cB(\cQ_p)/\cK(\cQ_p)$ be the Calkin algebra. Let  $\pi: \cB(\cQ_p)\to \cB(\cQ_p)/\cK(\cQ_p)$ be the natural homomorphism. Set
\begin{eqnarray}
A=\pi(S_1) 
\text{ and } B=\pi(S_2).
\end{eqnarray} Obviously, $[A,B]=0$. Moreover, by Lemma \ref{Lem:Yang} (1), $[A^*,B]=0$.
\begin{lem}\label{lem:calkin}
Let $A,B$ be defined as above, then $p(A,B)=0$ and 
$$
(I-A^*A)(I-B^*B)=(I-AA^*)(I-BB^*)=0.
$$
\end{lem}
\begin{proof}
Since $p(S_1,S_2)=S_{p}=0$,  $$p(A,B)=\pi(p(S_1,S_2))=0.$$  By $[A,B]=0$ and $[A^*,B]=0$, applying Lemma \ref{Lem:defect} (2)-(3) we have
$$
(I-A^*A)(I-B^*B)=\pi(\Delta_{\Q_{p}^*})=0,\text{ and }
(I-AA^*)(I-BB^*)=\pi(\Delta_{\Q_{p}})=0.
$$
\end{proof}
 An operator $T$ is algebraic, if there is a nonzero polynomial $p\in\mathbb C[z]$, such that $p(T)=0$. Moreover, define the total multiplicity of the zeros in $\mathbb D$ of a polynomial $p(z)$ by
 $$
 \ord_{\mathbb D}(p)=\sum_{\substack{\alpha\in\D,\, p(\alpha)=0}}
\ord_{\alpha}p.
 $$ 
 The following lemma is also of independent interest. 
\begin{lem}\label{Lem:normal}
Let $T$ be a contraction. If there is a {nonzero} polynomial $p\in \mathbb C[z]$ with $\ord_{\mathbb D}(p)\leq 1$ such that  $p(T)=0$,  then $T$ is normal. 
\end{lem}

\begin{proof}

Let $m_T$ be the minimal polynomial of $T$,  then   $m_T\mid p$. Hence $\ord_{\mathbb D}( m_T)\leq 1$. {We claim that
\[
\sigma(T)=Z(m_T)=\sigma_p(T).
\]
In fact, since $m_T(T)=0$, the spectral mapping theorem gives
$\sigma(T)\subseteq Z(m_T)$. For $\lambda\in Z(m_T)$, write
$m_T(z)=(z-\lambda)^k f(z), k\geq1.$ 
Then
$(T-\lambda I)^k f(T)=0$, and $f(T)\ne 0$ by the minimality of $m_T$.
Thus $(T-\lambda I)^k$ is not injective, which implies that $\lambda \in \sigma_p(T).$ We conclude that
\[
\sigma(T)\subseteq Z(m_T)\subseteq\sigma_p(T)\subseteq\sigma(T).
\]
The claim is proved.}
Since $T$ is a contraction, $\sigma(T)\subset\overline{\mathbb D}$. 
Next, we will prove the lemma in the following two cases.

\noindent{\bf Case 1.} $Z(m_T)\cap\mathbb T=\sigma(T)\cap\mathbb T=\emptyset$. {Since $\sigma(T)\ne\varnothing$, $m_T$ has at least one zero in $\mathbb D$.
By $\operatorname{ord}_{\mathbb D}(m_T)\le 1$, this zero is unique and simple,} i.e., there is a $\lambda_0\in\mathbb D$ such that $m_T(z)=z-\lambda_0$,  and hence $T-\lambda_0 I=0$, i.e. $T=\lambda_0 I$. Obviously, $T$ is normal. 

\noindent{\bf Case 2.} $Z(m_T)\cap\mathbb T=\sigma(T)\cap\mathbb T\not=\emptyset$. 
{For each $\lambda\in\sigma_p(T)\cap\mathbb T$, by
 \cite[\S~2, p.~205]{RieszSzNagy1943}
the eigenspace  $E_\lambda=\ker(T-\lambda I)$ is a reducing subspace of $T$.
It follows that for $\lambda_1,\lambda_2\in\sigma(T)\cap \mathbb T=\sigma_p(T)\cap\mathbb T$ and $\lambda_1\not=\lambda_2$, $E_{\lambda_1}\perp E_{\lambda_2}$.} Set $$H_{\partial}=\bigoplus_{\lambda\in \sigma(T)\cap\mathbb T} E_{\lambda}.$$ Then $H_{\partial}$ reduces $T$ and $T|_{H_\partial}$ is a unitary operator on $H_\partial$. Moreover, 
$$
T=\left(\begin{array}{cc} T|_{H_{\partial}^\perp} & \\ & T|_{H_{\partial}}\end{array}\right).
$$
Write $T_1 =T|_{H_{\partial}}$ and $T_2=T|_{H_{\partial}^\perp}$. Since \(m_T(T_2)=0\), every point of \(\sigma(T_2)\) is an eigenvalue of \(T_2\). If \(\lambda\in\sigma(T_2)\cap\mathbb T\), a corresponding eigenvector would belong to both \(H_\partial^\perp\) and \(E_\lambda\subset H_\partial\), which is impossible. Since $\sigma(T_1)=\sigma(T)\cap \mathbb T$ and $\sigma(T)\subset \overline{\mathbb D}$,  $$\sigma(T_2)=\sigma(T)\cap\mathbb D=Z(m_T)\cap\mathbb D.$$
 By the hypothesis, $\ord_{\mathbb D}(m_T)\leq 1$. If $Z(m_T)\cap \mathbb D=\emptyset$, then $H_\partial^\perp=\{0\}$ and $T=T_1$, which is unitary. Otherwise,  there is $\lambda_0\in\mathbb D$ such that $\sigma(T_2)=\{\lambda_0\}$.
 By Case 1,  $T_2=\lambda_0 I_{H_{\partial}^\perp}$. Therefore $T=\lambda_0 I_{H_\partial^\perp}\oplus T_1$, and hence $T$ is normal.
\end{proof}

 The following results are  standard consequences of the Wold  decompositions and we list the lemma without proof.

\begin{lem}\label{lem:wold-commutant-facts}
Let $V$ be an isometry.
\begin{itemize}
\item[(1)] There is a reducing decomposition $ H= H_u\oplus H_s$ such that $V|_{ H_u}$ is unitary and $V|_{ H_s}$ is unitarily equivalent to $M_z\otimes I_{ E}$ on $H^{2}(\D)\otimes  E$.
\item[(2)] If an operator $X$ on $H^{2}(\D)\otimes E$ commutes with both $M_z\otimes I$ and $M_z^{*}\otimes I$, then $X=I\otimes C$ for a unique $C\in\mathcal B( E)$.
\item[(3)] If $\sum_{j=0}^{d}M_{z}^{j}\otimes r_j(C)=0$, then $r_j(C)=0$ for every $j$.
\end{itemize}
\end{lem}


In what follows, for any compact operator $T$, let $s_n(T)$ be the $n$-th singular value of $T$, in nonincreasing order, repeated according to multiplicity.
As usual, we write $s_n(A)=O(n^{-\alpha})$ if there is a positive constant $C$ such that  $s_n(A)\le Cn^{-\alpha}$ for all $n\ge1$. For $r>0$, recall that the Schatten classes $\mathcal{S}_r$ and $\mathcal{S}_{r,\infty}$ are defined to be
\[
\mathcal{S}_r=\{A:\sum_{n\ge1}s_n(A)^r<\infty\},\quad
\mathcal{S}_{r,\infty}=\{A:\sup_{n\ge1}n^{1/r}s_n(A)<\infty\}.
\]
The Macaev ideal  is
$$
\mathcal{L}^{(1,\infty)}=\Bigl\{A:\sup_{L\ge1}\frac{\sum_{n=1}^Ls_n(A)}{\log(L+1)}<\infty\Bigr\}.
$$
For details, please refer to \cite{Connes1994}.
If $s_n(A)\le C/n$ for some constant $C>0$, then $$A\in\mathcal{S} _{1,\infty}\subset\mathcal{L}^{(1,\infty)}\subset\bigcap_{r>1}\mathcal{S}_r.$$ The following lemma is due to Allahverdiev \cite[Theorem 8.2.1]{Sjöstrand2019}. 

\begin{lem}\label{lem:minimax} 
Let $H_1,H_2$ be Hilbert spaces. For a compact operator \(A:H_1\to H_2\),
\[
s_n(A)=\inf\{\norm{A-R};\, \rank R<n\}=\inf\{\norm{A|_E};\,\codim E<n\}.
\]
\end{lem}
To continue, we also need the following lemma. 
\begin{lem}\label{lem:ideal}
Let $A$ and $B$ be  compact operators and $U, V$ be bounded operators. Then
\begin{eqnarray}\label{inequ:singlar-value}
s_n(UAV)\le\norm{U}\norm{V}s_n(A),\quad 
\end{eqnarray}
and
\begin{eqnarray}\label{inequ:singlar-value1}
s_{n+k-1}(A+B)\le s_n(A)+s_k(B),\quad
s_{n+k-1}(AB)\le s_n(A)s_k(B).
\end{eqnarray}
 Moreover, let $F$ be of finite rank. If $s_n(A)=O(n^{-\alpha})$, then $s_n(A+F)=O(n^{-\alpha})$.  Finally, for $N\in\mathbb N$, 
\begin{eqnarray}\label{singular-value}
s_n(A\otimes I_N)=s_{\lceil n/N\rceil}(A),
\end{eqnarray}
where $\lceil n/N\rceil$ is the smallest integer $K$ such that 
${n/N}\leq K $.
\end{lem}
Consequently, if \(A,B\in\mathcal{S}_{2,\infty}\), then \(AB\in\mathcal{S}_{1,\infty}\), and \(s_n(A^*A)=s_n(A)^2\).
The proof of Lemma \ref{lem:ideal} is standard. In fact, for the inequalities (\ref{inequ:singlar-value}-\ref{inequ:singlar-value1}), please refer to \cite[Chapter II]{GohbergKrein1969}. Further, it is obvious that the singular values of $A\otimes I_N$ are obtained by repeating each singular value of $A$ exactly $N$ times, and we get (\ref{singular-value}). 

At the end of this section, we list the following easy lemma.
\begin{lem}\label{lem:polar}
For a bounded operator \(T\), let \(T=W|T|\) be its polar decomposition. Then
\[
I-T^*T=W^*(I-TT^*)W+P_{\ker T},\qquad
I-TT^*=W(I-T^*T)W^*+P_{\ker T^*}.
\]
If \(T\) is Fredholm, both additional projections have finite rank.
\end{lem}

\begin{proof}
We have \(W^*W=I-P_{\ker T}\), \(WW^*=I-P_{\ker T^*}\), and \(TT^*=W|T|^2W^*\). Therefore
\[
W^*(I-TT^*)W=(I-P_{\ker T})-|T|^2=I-P_{\ker T}-T^*T.
\]
Similarly, \(W(I-T^*T)W^*=I-P_{\ker T^*}-TT^*\).
\end{proof}

\section{Arveson-Douglas conjecture over the bidisk}
In this section, we  prove Theorem \ref{thm:main1}. We begin with some canonical notations. For $a\in \mathbb D$, the M$\ddot{\text{o}}$bius transformation of $\mathbb D$ is defined by 
$$
\varphi_a(z)=\frac{z-a}{1-\bar{a}z}.
$$ The reproducing kernel of $H^2(\mathbb D^2)$ is defined by $$K_{\lambda}(z,w)=\frac{1}{(1-\overline{\lambda_1}z)(1-\overline{\lambda_2}w)},\quad\lambda=(\lambda_1,\lambda_2)\in\mathbb D^2,$$ and $k_{\lambda}=\frac{K_\lambda}{\|K_{\lambda}\|}$ is the normalized reproducing kernel. It is easy to verify that $k_\lambda$ converges to $0$ weakly as $\lambda\to\partial\mathbb D^2$.  The following lemmas have elementary proofs. 
\begin{lem}\label{lem:TM-two-point}
Let $a,b\in\mathbb D$ and put $e_0=k_a$, $e_1=\varphi_ak_b$. Then $\{e_0,e_1\}$ is an orthonormal basis of
\[
{\cal N}_{a,b}:=H^{2}(\mathbb D)\ominus \varphi_a\varphi_bH^{2}(\mathbb D).
\]
Moreover,
\begin{eqnarray}\label{eqn1}
M_{z}^{*}e_0=\overline a e_0, \text{ and }
M_{z}^{*}e_1=\overline b e_1+c(a,b)e_0,
\end{eqnarray}
where $c(a,b)=\sqrt{(1-|a|^{2})(1-|b|^{2})}$. The formula remains valid when $a=b$.

\end{lem}
\begin{proof}
Obviously, $\dim {\cal N}_{a,b}=2$ and $e_0\in {\cal N}_{a,b}$. Moreover, 
$$
\langle\varphi_a k_b,k_a\rangle={\sqrt{1-|a|^2}} \varphi_a(a)k_b(a)=0,
$$
and
$$
\langle \varphi_a\varphi_b f, \varphi_a k_b \rangle=\sqrt{1-|b|^2} \varphi_b(b) f(b)=0,
$$ 
i.e. $\{e_0,e_1\}$ is an orthonormal basis of ${\cal N}_{a,b}$. It remains to prove (\ref{eqn1}). Obviously, $M_z^* e_0=\bar{a} e_0$. Notice that 
$$
(M_z^* f)(z)=\frac{f(z)-f(0)}{z}.
$$ 
By direct calculations, 
\begin{eqnarray*}
M_z^* e_1&=&\frac{\varphi_a k_b-\varphi_a(0)k_b(0)}{z}\\
         &=&\frac{\sqrt{1-|b|^2}\varphi_a(z) K_b(z)+a\sqrt{1-|b|^2}}{z}\\
         &=&\sqrt{1-|b|^2}\left\{\frac{\varphi_a(z)K_{b}(z)-\varphi_a(z)}{z}+\frac{\varphi_a(z)+a}{z} \right\}\\
         &=&\sqrt{1-|b|^2}\bar{b}\varphi_a(z) K_b(z)+\sqrt{1-|b|^2}(1-|a|^2)K_a(z)\\
         &=&\bar{b} \varphi_a(z)k_b(z)+\sqrt{1-|b|^2}\sqrt{1-|a|^2}k_a(z)=\bar{ b} e_1+c(a,b)e_0.
\end{eqnarray*}
\end{proof}

\begin{lem}\label{lem:persistence-two-zeros}
Let $q\in\mathbb C[z,w]$ be contracted and $\zeta\in\mathbb T$. Suppose that $q(\zeta,\cdot)\not\equiv 0$ and $\nu_{q}(\zeta)\geq 2$. Choose two zeros $\alpha,\beta\in\mathbb D$, counting multiplicity,  such that $\alpha,\beta\in Z(q(\zeta,\cdot))$. For every sequence $0<r_n\uparrow1$, set $a_n=r_n\zeta$. Then there exist a subsequence $\{a_{n_k}\}$ of $\{a_n\}$, and zeros $\alpha_{n_k},\beta_{n_k}\in Z(q(a_{n_k},\cdot))\cap\mathbb D$ such that
$$
(w-\alpha_{n_k})(w-\beta_{n_k})|q(a_{n_k}, w), \text{ and }\lim\limits_{k\to\infty}(\alpha_{n_k},\beta_{n_k})=(\alpha,\beta).
$$
\end{lem}
\begin{proof}
For convenience, set $f_n(w)=q(a_n,w)$ and $f(w)=q(\zeta, w)$. Then it is easy to verify that $f_n$ converges to $f$ uniformly on any compact subset of $\mathbb C$.

\vskip1.5mm
\noindent{\bf Case 1.} $\alpha\not=\beta$. Obviously, we can choose a sequence $\varepsilon_k\downarrow 0$, such that
$$\overline {D(\alpha,\varepsilon_k)}\cup \overline {D(\beta,\varepsilon_k)}\subset \mathbb D
\text{ and }\overline {D(\alpha,\varepsilon_k)}\cap \overline {D(\beta,\varepsilon_k)}=\emptyset,$$
where $D(\lambda,\varepsilon_k)=\{z; |z-\lambda|<\varepsilon_k\}$ {for $\lambda\in \mathbb C$.}
Moreover, since $\alpha$, $\beta$ are isolated zeros of $f(\cdot)$,  the sequence $\varepsilon_k$ can be chosen such that $$\inf\limits_{|w-\alpha|=\varepsilon_k}|f|>0\text{ and } \inf\limits_{|w-\beta|=\varepsilon_k}|f|>0.$$
By Rouché's Theorem, for any fixed $k$ there is a sufficiently large $n_k$ such that $f_{n_k}$ has zeros $\alpha_{n_k}\in D(\alpha,\varepsilon_k)$ and $\beta_{n_k}\in D(\beta,\varepsilon_k)$. Since $\lim\limits_{k\to\infty}\varepsilon_k= 0$,  $$\lim\limits_{k\to\infty}\alpha_{n_k}=\alpha\text{ and } \lim\limits_{k\to\infty}\beta_{n_k}=\beta.$$ 
\noindent{\bf Case 2.} $\alpha=\beta$. Assume $\ord_{\alpha}(f)\geq 2$. Take  $\varepsilon_k\downarrow 0$ such that $$\overline {D(\alpha,\varepsilon_k)}\subset \mathbb D, \text{ and } \inf\limits_{|w-\alpha|=\varepsilon_k}|f|>0.$$ By  Rouché's Theorem again, we have $\alpha_{n_k},\beta_{n_k}\in Z(f_{n_k})\cap D(\alpha,\varepsilon_k)$, where $\alpha_{n_k}$ and $\beta_{n_k}$ can be the same point, and in this case $\ord_{\alpha_{n_k}}(f_{n_k})\geq 2$. Similarly
$$
\lim\limits_{k\to\infty}\alpha_{n_k}=\lim\limits_{k\to\infty}\beta_{n_k}=\alpha.
$$

\end{proof}

With the above preparations, we can prove Theorem \ref{thm:main1}. First, we  prove the necessity of Theorem \ref{thm:main1}. The main idea of the proof comes from \cite[Section 5]{GuoWang2007}. 
\begin{thm}\label{prop:scalar-necessity}
Assume that $q$ is a contracted polynomial.  
If $\Q_q$ is essentially normal, then $q$ is a sub-distinguished polynomial.
\end{thm}

\begin{proof}
The theorem will be proved by contradiction. Suppose $\nu_q(\zeta)\geq2$ for some $\zeta\in\mathbb T$. Choose $a_n,\alpha_n,\beta_n$ as in Lemma~\ref{lem:persistence-two-zeros}. Since $\alpha_n,\beta_n\in Z(q(a_n,\cdot))\cap \mathbb D$, $\{e_{0,n}, e_{1,n}\}$ is an orthonormal set in $H^2(\D)\ominus q(a_n,\cdot)H^2(\D)$, where
$$
e_{0,n}=k_{\alpha_n} \text{ and } e_{1,n}=\varphi_{\alpha_n}k_{\beta_n}.
$$
 Put
\[
x_n(z,w)=k_{a_n}(z)e_{0,n}(w)
\quad\text{and}\quad
y_n(z,w)=k_{a_n}(z)e_{1,n}(w).
\]
Then $x_n$ and $y_n$ are unit vectors with $x_n\perp y_n$. Moreover, both the sequences $\{x_n\}$ and $\{y_n\}$ converge weakly to $0$. 
Now, for \(f\in H^2(\mathbb D^2)\) and \(j=0,1\),
\[
\big\langle qf,k_{a_n}(z)e_{j,n}(w)\big\rangle_{H^2(\mathbb D^2)}
=
\sqrt{1-|a_n|^2}\,
\big\langle q(a_n,\cdot)f(a_n,\cdot),e_{j,n}\big\rangle_{H^2(\mathbb D)}
=0.
\]
Thus $x_n,y_n\in\Q_q$. By direct calculations, 
$$
S_2^{*}x_n=\overline{\alpha_n}x_n.
$$
It follows that 
\begin{eqnarray*}
\langle(S_2-\alpha_n I)x_n,(S_2-\alpha_n I)x_n\rangle&=&\langle S_2^*S_2x_n,x_n\rangle -|\alpha_n|^2 \|x_n\|^2\\
                                           &=&\langle[S_2^*,S_2]x_n,x_n\rangle+\langle S_2S_2^*x_n,x_n\rangle-|\alpha_n|^2 \|x_n\|^2\\
                                           &=&\langle[S_2^*,S_2]x_n,x_n\rangle.
\end{eqnarray*}
Since $\Q_q$ is essentially normal, $[S_2^*-\bar \alpha I, S_2-\alpha I]=[S_2^*,S_2]$ is compact, and hence $\langle[S_2^*,S_2]x_n,x_n\rangle$ tends to $0$. Then,
$$
\norm{(S_2-\alpha_n I)x_n}^2\longrightarrow0.
$$
On the other hand, Lemma~\ref{lem:TM-two-point} yields
$$
S_2^{*}y_n=\overline{\beta_n}y_n+c_nx_n,
$$
where
$$
c_n=\sqrt{(1-|\alpha_n|^{2})(1-|\beta_n|^{2})}.
$$
Since $x_n\perp y_n$,
$$
\norm{(S_2-\alpha_n I)x_n}\geq\abs{\inner{(S_2-\alpha_n I)x_n}{y_n}}
=\abs{\inner{x_n}{(S_2^{*}-\overline{\alpha_n}I)y_n}}
=c_n.
$$
By Lemma \ref{lem:persistence-two-zeros}, after passing to a common subsequence, we have  $\{\alpha_{n_k}\}\subset\{\alpha_n\}$ and $\{\beta{n_k}\}\subset\{\beta_n\}$, such that 
$$
\alpha_{n_k}\to \alpha\in\mathbb D \text{ and }\beta_{n_k}\to\beta\in\mathbb D. 
$$
It follows that
$$\norm{(S_2-\alpha_{n_k} I)x_{n_k}}\geq c_{n_k}\to \sqrt{(1-|\alpha|^{2})(1-|\beta|^{2})}>0,$$
which is a contradiction. Hence $\nu_q(\zeta)\leq1$ for every $\zeta\in\T$. Similarly,  $\nu'_q(\zeta)\leq1$ for every $\zeta\in\T$, i.e. $q$ is a sub-distinguished polynomial.  
\end{proof}
At the end of this section, we prove the sufficiency of Theorem \ref{thm:main1}. To do this, we need some notations, for $q(z,w)=\sum c_{jk}z^{j}w^{k}$, define
\[
q^{\#}(z,w)=\sum\overline{c_{jk}}z^{j}w^{k}
=\overline{q(\overline z,\overline w)}.
\]
If $q$ is contracted, so is $q^\#$. Moreover for any $\zeta\in\mathbb T$
\[
\nu_{q^\#}(\zeta)=\nu_{q}(\overline\zeta),
\text{ and }
\nu'_{q^\#}(\zeta)=\nu'_{q}(\overline\zeta).
\]

\begin{thm}\label{prop:scalar-sufficiency}
Let $q$ be a sub-distinguished  polynomial, then $\Q_q$ is essentially normal.
\end{thm}

\begin{proof}
Recall
$
A=\pi(S_1)$ and $B=\pi(S_2).
$
By Lemma \ref{lem:calkin},  $(A,B)$ is  doubly commuting and satisfies 
$$
q(A,B)=0,\quad
(I-A^*A)(I-B^*B)=0, \text{ and }
(I-AA^*)(I-BB^*)=0.
$$
By Lemma \ref{Lem:Yang},  \([S_1^*,S_2]\), \(\Delta_{\Q_q}\) and \(\Delta_{\Q_q^*}\) are compact.

Let $C^*(A,B)$ be the  $C^*$-algebra generated by $\{I, A, B\}$, then \(C^*(A,B)\) is separable, by the Gelfand--Naimark theorem \cite[Chapter 1]{Connes1994}, it admits a faithful unital representation $\tau$ on a Hilbert space $\mathcal H$.  
Without confusion, we identify $A$ and $B$
 with their images under this representation,  i.e., $A=\tau(A),B=\tau(B)$, acting on the Hilbert space $\mathcal H$. Define
$$
D_+=(I-B^*B)^{1/2},\quad
\K_+=\overline{C^*(B)D_+\mathcal H},
$$
and
$$
D_-=(I-BB^*)^{1/2},\quad
\K_-=\overline{C^*(B)D_-\mathcal H}.
$$
Since \(A\) doubly commutes with \(B\), both \(\K_+\) and \(\K_-\) reduce \(A\) and \(B\); moreover,
$$
(D_+(I-A^*A)^{1/2})^*(D_+(I-A^*A)^{1/2})=(I-A^*A)D_+^2=(I-A^*A)(I-B^*B)=0,
$$
so $(I-A^*A)^{1\over 2}D_+=0$. Since every \(x\in C^*(B)D_+\mathcal H\) has the form $x=TD_+\tilde{x}$ for some $T\in C^*(B)$, we have 
$$(I-A^*A)x=T(I-A^*A)D_+\tilde{x}=0,$$ and hence $\|Ax\|^2=\|x\|^2.$ Thus \(A|_{\K_+}\) is an isometry. Similarly,  $A^*|_{\K_-}$ is an isometry. 

Next, we will prove the theorem in the following steps. By symmetry, it suffices to prove that $B$ is normal. 

\medskip
\noindent\textbf{Step 1: \(B|_{\K_+}\) is normal.}

\medskip
Apply  Lemma \ref{lem:wold-commutant-facts} (1)  to the isometry \(A|_{\K_+}\). There is a reducing decomposition
\begin{eqnarray}\label{eq:decomposition}
\K_+=H_u\oplus H_s
\end{eqnarray}
such that $A|_{H_u}$ is unitary and $A|_{H_s}$ is unitarily equivalent to $M_z\otimes I_E$ on $H^2(\D)\otimes E$. 

Since both \(B|_{\K_+}\) and \(B|_{\K_+}^*\) commute with \(A|_{\K_+}\), they leave \(H_u=\bigcap_{n\ge0}A|_{\K_+}^n\mathcal K_+\) invariant. Hence \(H_u\) and \(H_s=\K_+\ominus H_u\) both reduce \(B|_{\K_+}\), and
\[
B|_{\K_+}=B|_{H_u}\oplus B|_{H_s},
\]
with respect to the decomposition (\ref{eq:decomposition}).

{Set $A_u=A|_{H_u}$ and $B_u=B|_{H_u}$.
Let $\mathcal A=C^*(I,A_u,B_u)$. 
Note that $A_u$ commutes with both $B_u$ and $B_u^*$ and
 $A_u$ is unitary.
Thus $A_u$ is central in $\mathcal A$.
For any nonzero irreducible $*$-representation $\rho$ of $\mathcal A$,
it follows that $\rho(A_u)$ commutes with $\rho(\mathcal A)$.
Schur's lemma~\cite[Theorem~5.1.5(1)]{Murphy1990} then implies $\rho(A_u)=\zeta I$ for some
$\zeta\in\mathbb C$. Since $\rho(A_u)$ is unitary, $\zeta\in\mathbb T$. Thus
\[
q(\zeta,\rho(B_u))=\rho(q(A_u,B_u))=0.
\]
Since $q$ is contracted, 
$q(\zeta,\cdot)$ is nonzero. Hence by $\nu_q(\zeta)\le 1$ and
Lemma~\ref{Lem:normal}, $\rho(B_u)$ is normal. Therefore $\rho([B_u^*,B_u])=0$ for
every irreducible representation $\rho,$ which implies that $[B_u^*,B_u]=0$.}


On  $H_s$, the operator $A_s$ is unitarily equivalent to $M_z\otimes I_E$.  Since $B_s$ commutes with \(A_s\) and \(A_s^*\), by Lemma \ref{lem:wold-commutant-facts} (2), there exists a contraction $C\in\B(E)$ such that
$
B_s=I\otimes C.
$
Write
$
q(z,w)=\sum_{j=0}^d z^j q_j(w).
$
Then $q(A_s,B_s)=0$ implies
$$
\sum_{j=0}^d M_z^j\otimes q_j(C)=0.
$$
By Lemma \ref{lem:wold-commutant-facts}(3),  
$$
q_j(C)=0, \text{ for } 0\leq j\leq d.
$$
It follows that for any $\zeta\in\mathbb T$, $q(\zeta,C)=0$.
Applying Lemma \ref{Lem:normal} again, we conclude that $C$ is normal, and hence $B_s=I\otimes C$ is normal. It follows that $B|_{\K_+}$ is normal.

\medskip
\noindent\textbf{Step 2: $B|_{\K_-}$ is normal.}

\medskip
Consider the doubly commuting pair $(A^*,B^*)$ on $\K_-$. Note that $A^*|_{\K_-}$ is an isometry. Define
$$
q^\#(z,w)=\overline{q(\bar z,\bar w)}.
$$
Obviously $q^\#$ is contracted and
$$
\nu_{q^\#}(\zeta)=\nu_{q}(\overline\zeta)\le1,\quad
\nu'_{q^\#}(\zeta)=\nu'_{q}(\overline\zeta)\le1.
$$
Moreover, taking adjoints of \(q(A,B)=0\), we have
\[
q^\#(A^*,B^*)=0.
\]
Therefore, applying the same argument as in Step 1 to \((A^*,B^*)\) and \(q^\#\), we obtain that \(B^*|_{\K_-}\) is normal, and hence \(B|_{\K_-}\) is normal.

\medskip
\noindent\textbf{Step 3: $B$ is normal on all of $\mathcal H$.}

\medskip
To obtain the normality of $B$, set
$$
\K_0=\overline{\K_++\K_-}.
$$
Since both $\K_+$ and $\K_-$  reduce $B$, so does $\K_0$. By Step 1 and Step 2,  both $B|_{\K_+}$ and $B|_{\K_-}$ are normal, hence the self-commutator $[B^*,B]$ vanishes on $\K_++\K_-$. By continuity it also vanishes on \(\K_0\).

For $x\in \K_0^\perp$, we have $x\perp\K_+$ and $x\perp\K_-$. Since $D_+\mathcal H\subset\K_+$, we have $\ip{D_+y}{x}=0$ for all $y\in\mathcal H$, so $D_+x=0$. Similarly $D_-x=0$. Thus
$$
(I-B^*B)x=D_+^2x=0,\quad
(I-BB^*)x=D_-^2x=0,
$$
i.e.\ $B^*Bx=x=BB^*x$.  It follows that $[B^*,B]=0$, i.e. $B$ is normal. 

\end{proof}

\begin{proof}[The proof of Corollary \ref{cor1.3}] 
Let \(p\) be the contracted part of \(GCD (I_V)\). Let \(V_1\) be the union of the one-dimensional irreducible components of \(V\), then $Z(p)\cap\mathbb D^2=V_1$. Then it is obvious that \(p^2\) is the
contracted part of \(GCD(I_V^2)\). Hence 
\([I_V^2]^\perp\) and \([p^2]^\perp\) have the same essential normality.
By Theorem~\ref{thm:main1}, \([p^2]^\perp\) is essentially normal if and
only if \(2\nu_p\le 1\) and \(2\nu'_p\le 1\) on \(\mathbb T\), which by
\eqref{shizi1.1} is equivalent to \(\nu_p=\nu'_p=0\). This is equivalent to \(V_1\) being distinguished, which proves the corollary.
\end{proof}}

\section{Geometry of distinguished varieties and operator estimations}\label{sec:geometry}

To get the $(1,\infty)$-essential normality of distinguished quotient modules in $H^2(\mathbb D^2)$, we need to analyze the geometric and analytical structure of distinguished varieties. {Let $V\subseteq\mathbb D^2$ be a distinguished variety.
A nonzero polynomial $p\in\mathbb C[z,w]$ is called a minimal
defining polynomial for $V$ if $V=Z(p)\cap\mathbb D^2$ and
$p$ divides every polynomial in $\mathbb C[z,w]$ that vanishes on $V$. The following result is due to  Knese \cite{Knese2010}. }

\begin{lem}\cite[Proposition 4.1]{Knese2010}\label{thm:knese}
If \(p\) is a minimal defining polynomial of a distinguished variety, then
\[
Z(p)\subset\D^2\cup\T^2\cup\E^2,
\]
where $\E^2=\{(z,w);\, |z|>1 \text{ and }|w|>1\}.$
\end{lem}

Let \(q\) be contracted and distinguished. Write \(q=c\mathop{\prod}\limits_{k=1}^tq_k^{n_k}\), where the \(q_k\) are irreducible polynomials and \(n_k\ge1\). 
Set 
$$
\widetilde{q}=\prod_{k=1}^tq_k,
$$ then $\widetilde{q}$ is a minimal defining polynomial of $Z(q)\cap\mathbb D^2$.  Indeed, if $p$ is a polynomial such that 
$$
Z(q)\cap \mathbb D^2\subset Z(p),
$$ then $q_k|p$. Otherwise, since $q_k$ is irreducible, $GCD(q_k,p)=1$ and $Z(q_k)\cap Z(p)$ is a finite set, {which contradicts the fact that $Z(q_k)\cap Z(p)$
contains the infinite set $Z(q_k)\cap\mathbb D^2$.} By Lemma~\ref{thm:knese},
\begin{eqnarray}\label{Property:Distinguished}
Z(q)=Z(\widetilde{q})\subset\D^2\cup\T^2\cup\E^2. 
\end{eqnarray}

Let $m=\deg_z q$, and write
\begin{equation}\label{atm21}
q(z,w)=\sum_{j=0}^ma_j(w)z^j.
\end{equation}

\begin{lem}\label{lem:nondegenerate}
Suppose \(q\) is nonconstant and satisfies (\ref{Property:Distinguished}). Then
\begin{eqnarray}\label{Zero:am}
a_m(w)\neq0, \text{ for }w\in\overline{\D}
\end{eqnarray}
and
\begin{eqnarray}\label{Zero:a0}
a_0(\eta)=q(0,\eta)\neq0,\text{ for }\eta\in\T.
\end{eqnarray}
\end{lem}

\begin{proof}
{
Applying \cite[Lemma~2.5 and Proposition~4.3]{Knese2010}
to the irreducible factors of \(q\), we see that the polynomial
\(R(z,w)=z^m q(1/z,w)\) has no zeros on
\(\overline{\D}^{\,2}\setminus\T^2\).
Since \(R(0,w)=a_m(w)\), we have \eqref{Zero:am}.
For \(\eta\in\T\), we have \((0,\eta)\in\D\times\T\), so
\eqref{Property:Distinguished} implies \(q(0,\eta)\ne0\).}

%
%
\end{proof}

Set 
\begin{eqnarray} b_j(w)=\frac{a_j(w)}{a_m(w)}\text{ for }0\le j<m, \text{ and }b_m(w)=1.\end{eqnarray} Then
\begin{equation}\label{nozero}
\widehat q(z,w)=a_m(w)^{-1}q(z,w)=z^m+\sum_{j=0}^{m-1}b_j(w)z^j.
\end{equation}
Define the \(m\times m\) companion matrix function
\begin{eqnarray}\label{Coefficient:matrix}
F(w)=\begin{pmatrix}
0&0&\cdots&0&-b_0(w)\\
1&0&\cdots&0&-b_1(w)\\
0&1&\cdots&0&-b_2(w)\\
\vdots&\vdots&\ddots&\vdots&\vdots\\
0&0&\cdots&1&-b_{m-1}(w)
\end{pmatrix}.
\end{eqnarray}
When $m=1$, this means $F(w)=(-b_0(w))$. When $m>1$, by the definition of determinant,
$$
\det(tI_m-F(w))=t^m+\sum_{j=0}^{m-1}b_j(w)t^j=\widehat q(t,w).
$$
Notice that $Z(\widehat{q})\cap \mathbb D^2=Z(q)\cap\mathbb D^2$, which is a distinguished variety. 
{For \(\eta\in\mathbb T\), if \(\widehat q(z,\eta)=0\), then
\(q(z,\eta)=a_m(\eta)\widehat q(z,\eta)=0\). Hence by
\eqref{Property:Distinguished}, 
\(z\in\mathbb T\). Therefore \(Z(\widehat q(\cdot,\eta))\subseteq\mathbb T\).
It follows from \(\det(zI_m-F(\eta))=\widehat q(z,\eta)\) that
\[
\sigma(F(\eta))=Z(\widehat q(\cdot,\eta))\subseteq\mathbb T.
\]}


We include a proof of the following estimate.  
\begin{lem}\label{lem:energy}
Let $T\in M_m(\C)$ satisfy $\sigma(T)\subset\T$, and set
$$
\kappa_m=\frac{1}{m(2^m-1)^2}.
$$
Then for every $K\in\N_0$ and $v\in\C^m$,
$$
\sum_{k=0}^K\norm{T^kv}^2\ge\kappa_m(K+1)\norm{v}^2.
$$
\end{lem}

\begin{proof}
List the eigenvalues of \(T\), with algebraic multiplicity, as \(\lambda_1,\dots,\lambda_m\). Put
$$
L=\Bigl\lfloor\frac{K}{m}\Bigr\rfloor+1,
$$
i.e., $L$ is the integer satisfying ${K\over m}<L\leq {K\over m}+1$. Let
$
h_j(z)=\frac1L\sum\limits_{\ell=0}^{L-1}(\overline{\lambda_j}z)^\ell.$
Define
\[
a(z)=1-\prod_{j=1}^m(1-h_j(z)).
\]
{Obviously, \(h_j(\lambda_j)=1\). Then
\(1-h_j(z)=(z-\lambda_j)g_j(z)\) for some \(g_j\in\mathbb C[z]\).
Hence
\[
1-a(z)
=\prod_{j=1}^{m}(1-h_j(z))
=\left(\prod_{j=1}^{m}(z-\lambda_j)\right)
 \left(\prod_{j=1}^{m}g_j(z)\right).
\]
%
%
Therefore the characteristic polynomial $p_T=\mathop{\prod}\limits_{j=1}^{m}(z-\lambda_j)$ of $T$ divides $(1-a(z))$.} {It follows from Cayley--Hamilton Theorem that 
\begin{equation}\label{atm}
a(T)=I_m.
\end{equation}}
{Set \(P_0=1\) and \(P_j=\mathop{\prod}\limits_{i=1}^{j}(1-h_i)\) for \(1\le j\le m\).
Since \(P_{j-1}-P_j=h_jP_{j-1}\), we have
\begin{equation}\label{atm2}
a=1-P_m=\sum_{j=1}^{m}h_j\prod_{i<j}(1-h_i).
\end{equation}
By the definition of $h_j,$ it is easy to verify that \(\|h_j\|_{H^2(\D)}=L^{-1/2}\) and
\(\|1-h_i\|_{H^\infty(\D)}\le 2.\) Hence by \eqref{atm2},
\[
\|a\|_{H^2(\D)}
\le \sum_{j=1}^{m}\|h_j\|_{H^2(\D)}\prod_{i<j}\|1-h_i\|_{H^\infty(\D)}
\le \frac{1}{\sqrt L}\sum_{j=1}^{m}2^{j-1}
=\frac{2^m-1}{\sqrt L}.
\]
Since \(\deg a\le m(L-1)\le K\), write \(a(z)=\sum\limits_{k=0}^{K}c_kz^k\).
Therefore
\begin{equation}\label{atm1}
\sum_{k=0}^{K}|c_k|^2=\|a\|_{H^2(\mathbb D)}^2\le \frac{(2^m-1)^2}{L}.
\end{equation}
Thus, by \eqref{atm} and \eqref{atm1},
\[
\begin{aligned}
\norm{v}^2
=\norm{a(T)v}^2
=\left\|\sum_{k=0}^{K}c_kT^kv\right\|^2
\le \frac{(2^m-1)^2}{L}\sum_{k=0}^{K}\norm{T^kv}^2.
\end{aligned}
\]}
Since \(L\ge \frac{K+1}{m}\), the result follows.
\end{proof}

 Let \(P_+\) be the orthogonal projection from \(L^2(\T)\otimes \C^m\) onto \(H^2(\mathbb D)\otimes \mathbb C^m\), and \(P_-=I-P_+\).  For convenience, for $\rho>0$, let $\mathbb D_{\rho}=\{w,|w|<\rho\}$. We have the following key estimation.

\begin{lem}\label{lem:highfreq}
Let \(G\) be an analytic \(m\times m\) matrix-valued function on \(|w|<\rho_0\), where \(\rho_0>1\), and \(\sigma(G(e^{i\eta}))\subset\T\) for every \(\eta\in\mathbb R\). Then there exist \(c_0>0\), \(0<\theta\le1\), and \(L_0\ge1\) such that $\text{ for }L\ge L_0,\ g\in w^LH^2(\mathbb D)\otimes \mathbb C^m$,
\[
\sum_{k=0}^{\lfloor\theta L\rfloor}\norm{M_{G^k}^{*}g}^2\ge c_0L\norm{g}^2.
\]
\end{lem}
\begin{proof}
Since $G(w)^k$ is a matrix-valued analytic function on $\mathbb D_{\rho_0}$, there are $m\times m$ matrices $A_{k,j}$ such that  $G(w)^k=\sum\limits_{j=0}^\infty A_{k,j}w^j.$ For $\rho$ with $1<\rho<\rho_0$, by Cauchy's integral formula $$
A_{k,j}={1\over 2\pi i}\int_{|w|=\rho} \frac{G(w)^k}{w^{j+1}} dw,
$$
and hence
\[
\norm{A_{k,j}}\le B^k\rho^{-j},
\]
where $B=\max\Bigl\{1,\mathop{\max}\limits_{|w|=\rho}\norm{G(w)}\Bigr\}
$. For \(u\in H^{2}(\mathbb D)\otimes\mathbb C^m\), write $g=w^L u$.  Then
\[
{\left(G(e^{i\eta})\right)^{k*}}g(e^{i\eta})=\sum_{j=0}^\infty A_{k,j}^*e^{i(L-j)\eta}u(e^{i\eta}).
\]
{For \(0\le j\le L\), the function \(A_{k,j}^*w^{L-j}u\)
belongs to \(H^2(\mathbb D)\otimes\mathbb C^m\).} 
Hence
\[
\norm{P_-\left({G}^{*k}g\right)}_{L^2}=\norm{P_-\left(\sum_{j=L+1}^{\infty} A_{k,j}^*w^{L-j}u\right)}_{L^2}\le\sum_{j=L+1}^\infty\norm{A_{k,j}}\norm{g}\le\frac{B^k\rho^{-L}}{\rho-1}\norm{g}.
\]
For each \(e^{i\eta}\in\T\), applying Lemma~\ref{lem:energy} to \(T=G(e^{i\eta})^*\) and integrating over $\mathbb T$, we have 
$$
\sum_{k=0}^K\norm{G(e^{i\eta})^{*k}g(e^{i\eta})}_{L^2}^2\ge\kappa_m(K+1)\norm{g}^2.
$$
Since \(P_+\) and \(P_-\) are complementary,
\begin{eqnarray}\label{estimate-Key}
\sum_{k=0}^K\norm{M_{G^k}^{*}g}^2
&=&\sum_{k=0}^K\left(\norm{G(\cdot)^{*k}g(\cdot)}_{L^2}^2-\norm{P_-G(\cdot)^{*k}g(\cdot)}_{L^2}^2\right)\nonumber\\
&\ge&\Bigl\{\kappa_m(K+1)-\frac{\rho^{-2L}}{(\rho-1)^2}\sum_{k=0}^KB^{2k}\Bigr\}\norm{g}^2\nonumber\\
 &\geq& (K+1)\Big({\kappa_m-\frac{\rho^{-2L}B^{2K}}{(\rho-1)^2}}\Big)\|g\|^2.
\end{eqnarray}
Let
\[
\theta=\min\Bigl\{1,\frac{\log\rho}{2\log(2B)}\Bigr\},
\]
and set $ K=\lfloor\theta L\rfloor.$ Since $B\geq 1$, by the definition of $\theta$, $2K\log B\leq 2\theta L \log B\leq L\log \rho$, and we have
 $$\rho^{-2L}B^{2K}\le\rho^{-L}.$$ 
 Since $\rho^{-L}\to 0$ as $L\to\infty$, there is an  \(L_0>0\)  such that for any $L>L_0$, \begin{eqnarray}\label{inequ:L}\rho^{-L}/(\rho-1)^2\le\kappa_m/2.\end{eqnarray} Substituting \eqref{inequ:L} in \eqref{estimate-Key} yields the result.
\end{proof}

\section{$(1,\infty)$-essential normality of distinguished quotient module}\label{sec:defects}

In the present section, we prove the $(1,\infty)$-essential normality of distinguished quotient modules. For \(f\in\Q_q\), write
\[
f(z,w)=\sum_{k=0}^\infty z^kf_k(w),\qquad f_k\in H^2(\D).
\]
{By Lemma \ref{lem:nondegenerate}, $a_m(\cdot)$ has no zeros on $\overline{\D}.$
Hence by \eqref{nozero} \(\Q_q=\ker M_q^*=\ker M_{\widehat{q}}^*\),} Therefore 
\[
M_{\widehat{q}}^*f=\sum_{k=0}^\infty z^k\Bigl(f_{k+m}+\sum_{j=0}^{m-1}M_{b_j}^*f_{k+j}\Bigr),
\]
where $b_j=a_j/a_m$ and $\{a_j\}_{j=0}^m$ are defined in \eqref{atm21}.
Thus,
\begin{eqnarray}\label{repr-Qpfunction}
f\in\Q_q\iff f_{k+m}=-\sum_{j=0}^{m-1}M_{b_j}^*f_{k+j} \text{ for }k\geq 0.
\end{eqnarray}
Define
$
v_k=(f_k,f_{k+1},\dots,f_{k+m-1})^{\mathrm T},
$
then $v_k\in H^2(\mathbb D)\otimes \mathbb C^m$. 
Now, recall the matrix-valued multiplier $F(\cdot)$ defined in \eqref{Coefficient:matrix}. Then 
\[
 M_F^*=
 \begin{pmatrix}
 0&I&0&\cdots&0\\
 0&0&I&\cdots&0\\
 \vdots&\vdots&\vdots&\ddots&\vdots\\
 0&0&0&\cdots&I\\
 -M_{b_0}^*&-M_{b_1}^*&-M_{b_2}^*&\cdots&-M_{b_{m-1}}^*
 \end{pmatrix}.
\]
It can be verified 
\[
v_{k+1}=M_F^*v_k, \text{ and } v_k=M_F^{*k}v_0.
\]
Each \(\norm{f_\ell}^2\) occurs \(\min\{m,\ell+1\}\) times, so
\[
\sum_{k=0}^\infty\norm{v_k}^2=\sum_{\ell=0}^\infty\min\{m,\ell+1\}\norm{f_\ell}^2\le m\norm{f}_{H^2(\mathbb D^2)}^2.
\]
Define the  map $J_z:\Q_q\to H^2(\mathbb D)\otimes \mathbb C^m$ by
\[
J_zf=(f_0,\dots,f_{m-1})^{\mathrm T}.
\]
Clearly \(\norm{J_z}\le1\). Moreover, if $J_zf=0$, by (\ref{repr-Qpfunction}) $f=0$.

\begin{prop}\label{prop:Jz}
There exists \(A_q<\infty\) such that for any $n\geq 1$,
\[
s_n(J_z)\le A_qn^{-1/2}.
\]
\end{prop}

\begin{proof}
Let $P_{<L}$ denote the orthogonal projection on $H^2(\mathbb D)\otimes\mathbb C^m$ onto
\[
\operatorname{span}\{w^\ell e_j : 0\le \ell < L,\ 1\le j\le m\}.
\]
Then $\operatorname{rank}P_{<L}=mL$. Define
\[
\mathcal{X}_L=\ker(P_{<L}J_z),
\]
then $\mathcal{X}_L\subset \Q_q$.
Since $\operatorname{ran}(P_{<L}J_z)\subset\operatorname{ran}P_{<L}$, we have
\[
\operatorname{codim}_{\Q_q}\mathcal{X}_L=\dim\operatorname{ran}(P_{<L}J_z)\le mL.
\]
For any $f\in\mathcal{X}_L$, $P_{<L}J_z f=0$, which implies that
\[
J_z f\in w^L H^2(\mathbb D)\otimes \mathbb C^m.
\]
Recall $v_k=M_F^{*k}v_0=M_F^{*k}J_z f$ and the bound
\[
\sum_{k=0}^\infty \|v_k\|^2 \le m\|f\|^2.
\]
Apply Lemma~\ref{lem:highfreq} with $g=J_z f$. For $L\ge L_0$,
\[
c_0 L\|J_z f\|^2
\le \sum_{k=0}^{\lfloor\theta L\rfloor}\|M_F^{*k}J_z f\|^2
= \sum_{k=0}^{\lfloor\theta L\rfloor}\|v_k\|^2
\le m\|f\|^2.
\]
Therefore
\[
\|J_z f\| \le \sqrt{\frac{m}{c_0}}\, L^{-1/2}\|f\|,\qquad f\in\mathcal{X}_L.
\]
Let $P_{\mathcal{X}_L}$ be the orthogonal projection from $\Q_q$ onto $\mathcal{X}_L$, and set
\[
R_L = J_z (I-P_{\mathcal{X}_L}).
\]
Then $\operatorname{ran}R_L\subset J_z(\mathcal{X}_L^\perp)$ and $\dim\mathcal{X}_L^\perp=\operatorname{codim}\mathcal{X}_L\le mL$, so $\operatorname{rank}R_L\le mL$. Now, on $\mathcal{X}_L$, $$J_z-R_L = J_z P_{\mathcal{X}_L},$$ and  hence
\begin{eqnarray}\label{compactnessJz}
\|J_z - R_L\|
= \sup_{f\in\mathcal{X}_L,\|f\|=1}\|J_z f\|
\le \sqrt{\frac{m}{c_0}}\, L^{-1/2}.
\end{eqnarray}
It follows that $J_z$ is  compact. By Lemma~\ref{lem:minimax},
\[
s_{mL+1}(J_z)\le \|J_z-R_L\| \le \sqrt{\frac{m}{c_0}}\, L^{-1/2},\quad L\ge L_0.
\]
Now take arbitrary $n\ge 2m(L_0+2)$ and set $L=\lfloor (n-1)/m\rfloor$. Then $mL+1\le n$, $L\ge L_0$, and $L\ge n/(2m)$. Monotonicity of singular values yields
\[
s_n(J_z)^2 \le s_{mL+1}(J_z)^2 \le \frac{m}{c_0 L} \le \frac{2m^2}{c_0 n}.
\]
For the finitely many remaining small values of $n$, the bound $s_n(J_z)\le\|J_z\|\le1$ holds. Enlarging the constant $A_q$ to absorb these cases, we obtain
\[
s_n(J_z)\le A_q n^{-1/2},\qquad n\ge1,
\]
as desired.
\end{proof}

 For convenience, set $E_z=L(0)|_{\Q_q}$ and $E_w=R(0)|_{\Q_q}$, where $L(0)f(z,w)=f(0,w)$ and $R(0)f(z,w)=f(z,0)$ were introduced by Yang \cite{Yang1999}. 
Let \(\pi_1:H^2(\mathbb D)\otimes \mathbb C^m\to H^2(\D)\) be the projection onto the first coordinate, then 
\begin{eqnarray}
E_z=\pi_1J_z.
\end{eqnarray}
Similarly, let $d=\deg_w q$, and $\tilde{\pi}_1: H^2(\mathbb D)\otimes \mathbb C^d\to H^2(\mathbb D)$ be the projection onto the first coordinate too, then 
$$
E_w=\tilde{\pi}_1 J_w.
$$
 Hence there is $A_q>0$ such that 
\[
s_n(E_z)\le s_n(J_z)\le A_qn^{-1/2}, \text{ and }s_n(E_w)\le s_n(J_w)\le A_qn^{-1/2}.
\]
For \(h\in H^2(\D)\),
\[
\ip{E_zf}{h}=\ip{f}{1\otimes h}=\ip{f}{P_{\Q_q}(1\otimes h)},
\]
that is,
$$
 E_z^*h=P_{\Q_q}(1\otimes h).
$$
Obviously, the operator \(I-M_zM_z^*\) is the projection onto \(H_w^2(\D)\), where  $H_w^2(\mathbb D)$ denotes the Hardy space in the variable $w$. Thus
\[
\Delta_{S_1}=I_{\Q_q}-P_{\Q_q}M_zM_z^*|_{\Q_q}=P_{\Q_q}(I-M_zM_z^*)|_{\Q_q}=E_z^*E_z.
\]
Combining with Lemma~\ref{lem:ideal}, we have the following estimation.
\begin{lem}\label{compact:defects}
 With the above notations, the defect operators $\Delta_{S_1}$ and $\Delta_{S_2}$ are compact; moreover,
\[
s_n(\Delta_{S_1})\le A_q^2n^{-1}\text{ and }s_n(\Delta_{S_2})\le A_q^2n^{-1}.
\]
\end{lem}

The main idea of the following lemma comes from \cite{GuoWangZhao2023}, which is the key to get the Fredholmness of $S_1$ and $S_2$.

\begin{lem}\label{lem:rightinverse}
Suppose $h(z,w)=\sum_{j=0}^m a_j(w) z^j$ and $h(0,\eta)\neq 0$ for every $\eta\in\mathbb T$.
Then $S_1^*\colon \mathcal Q_h\to \mathcal Q_h$ is surjective and admits a bounded right inverse. Consequently $S_1$ is injective and has closed range.
\end{lem}

\begin{proof}
Set $\delta=\min_{\eta\in\mathbb T}|a_0(\eta)|>0$.
Define $A_0 = M_{a_0}^* M_{a_0}$. Since $|a_0|\ge\delta$ on $\mathbb T$, we have $A_0\ge \delta^2 I$, so $A_0$ is positive and invertible.
We construct a bounded right‑inverse for $M_{a_0}^*$ by setting
\[
R_0 = M_{a_0} A_0^{-1}.
\]
Direct substitution yields
\[
M_{a_0}^* R_0 = M_{a_0}^* M_{a_0} A_0^{-1}=A_0 A_0^{-1}=I.
\]
Furthermore,
\[
R_0^* R_0 = \bigl(M_{a_0}A_0^{-1}\bigr)^* M_{a_0}A_0^{-1}
=A_0^{-1}M_{a_0}^*M_{a_0}A_0^{-1}=A_0^{-1}A_0 A_0^{-1}=A_0^{-1}.
\]
From $A_0\ge \delta^2 I$ we obtain $A_0^{-1}\le \delta^{-2}I$, hence
$\|R_0\|^2=\|R_0^*R_0\|=\|A_0^{-1}\|\le\delta^{-2}$, that is, $\|R_0\|\le \delta^{-1}$.

Given $f=\sum\limits_{k\ge 0} z^k f_k\in \mathcal Q_h$, let $$g_0=-R_0\sum_{j=1}^m M_{a_j}^* f_{j-1}$$ and set 
\[
g:=\mathcal R_z f=g_0 + z f.
\]
Since $R_0$ and  $M_{a_j}^*$ are bounded, there exists a constant $C_0>0$ depending only on $h$ such that $\|g_0\|\le C_0\|f\|$.
Since $\|zf\|=\|f\|$, we get
\[
\|g\|^2 = \|g_0\|^2 + \|zf\|^2 \le (C_0^2+1)\|f\|^2,
\]
which shows that $\mathcal R_z$ is bounded.
Comparing the Taylor coefficients of $g$, we have $g_k = f_{k-1}$ for all $k\ge 1$. By the definition of $g_0$,
\[
\sum_{j=0}^m M_{a_j}^* g_j=0,\text{ and }
\sum_{j=0}^m M_{a_j}^* g_{k+j}=0, \text{ for }k\ge 1.
\]
Combining these identities shows $M_h^* g=0$, so $g\in\mathcal Q_h$.
By construction, $S_1^* \mathcal R_z f = M_z^* g = f$. Taking adjoints of this equality yields $\mathcal R_z^* S_1 = I$.
The existence of the left inverse $\mathcal R_z^*$ implies that $S_1$ is injective and has closed range.
\end{proof}

\begin{prop}\label{prop:fredholm}
Let \(q\) be a distinguished polynomial. Then for the quotient module $\mathcal Q_q$, both $S_1$ and $S_2$ are injective Fredholm operators.
\end{prop}

\begin{proof}
By Lemma~\ref{lem:nondegenerate}, the hypotheses of Lemma~\ref{lem:rightinverse} holds, so $S_1$ is injective with closed range.
By Lemma \ref{compact:defects}, $\Delta_{S_1}=I-S_1S_1^*$ is compact.
For any $x\in\ker S_1^*$, we have
\[
\Delta_{S_1}x = (I-S_1S_1^*)x = x.
\]
Since $\Delta_{S_1}$ is compact, $$\dim\ker S_1^*\leq \dim\ker (I-\Delta_{S_1})<\infty.$$
Moreover, by Lemma \ref{lem:rightinverse}, $S_1$ is injective and has closed range, therefore it is Fredholm.
The same reasoning implies that $S_2$ is also Fredholm.
\end{proof}

Let $W|S_1|$ denote the polar decomposition of $S_1$. By Lemma~\ref{lem:polar},
\[
\Delta_{S_1^*}=W^*\Delta_{S_1}W,
\qquad
s_n\bigl(\Delta_{S_1^*}\bigr)\le s_n\bigl(\Delta_{S_1}\bigr)\le C_q n^{-1}.
\]
Similarly, $s_n\bigl(\Delta_{S_2^*}\bigr)=O_q(n^{-1})$.
At the end of this section, we summarize the above reasoning as the following theorem.
\begin{thm}\label{estimateSingular-defects}
Let $q$ be a nonconstant distinguished polynomial. Then for the quotient module $\mathcal Q_q$, we have 
\[
\begin{aligned}
s_n(\Delta_{S_1})&=O_q(n^{-1}), & s_n(\Delta_{S_2})&=O_q(n^{-1}),\\
s_n\bigl(\Delta_{S_1^*}\bigr)&=O_q(n^{-1}) \text{ and } & s_n\bigl(\Delta_{S_2^*}\bigr)&=O_q(n^{-1}).
\end{aligned}
\]
\end{thm} 

Now, we are ready to prove our main result Theorem \ref{thm:scalar}.
\vskip2.5mm
\noindent\emph{Proof of Theorem \ref{thm:scalar}.} Relative to \(H=[q]\oplus\Q_q\), write
\[
M_z=\begin{pmatrix}R_z&\Theta_1\\0&S_1\end{pmatrix},\text{ and }
M_w=\begin{pmatrix}R_w&\Theta_2\\0&S_2\end{pmatrix}.
\]
For convenience we will write $M_1=M_z$, $M_2=M_w$, $S_1=S_z$ and $S_2=S_w$. Set $$\Theta_i=P_{[q]}M_i|_{\Q_q}.$$
The lower-right corner of \(M_i^*M_i=I\) shows
\[
\Theta_i^*\Theta_i=I-S_i^*S_i=\Delta_{S_i^*}.
\]
Thus \(\Theta_i\) is compact and
\[
s_n(\Theta_i)=s_n(\Theta_i^*\Theta_i)^{1/2}=O_q(n^{-1/2}),\  \Theta_i\in\mathcal{S}_{2,\infty}.
\]
The lower-right corner of \(M_z^*M_w=M_wM_z^*\) is
\[
\Theta_1^*\Theta_2+S_1^*S_2=S_2S_1^*.
\]
Hence
\[
[S_1^*,S_2]=-\Theta_1^*\Theta_2.
\]
By Lemma~\ref{lem:ideal},
\[
s_{2n-1}([S_1^*,S_2])\le s_n(\Theta_1)s_n(\Theta_2)\le C_qn^{-1}.
\]
Monotonicity gives \(s_k([S_1^*,S_2])\le C_q'k^{-1}\). The other cross-commutator is its adjoint and has the same singular values. For the self-commutators,
\[
[S_i^*,S_i]=\Delta_{S_i}-\Delta_{S_i^*},
\]
and Lemma~\ref{lem:ideal} yields
\[
s_{2n-1}([S_i^*,S_i])\le s_n(\Delta_{S_i})+s_n(\Delta_{S_i^*})=O_q(n^{-1}).
\]
Monotonicity again implies the desired estimation. Polynomial commutators are handled by the standard expansion
\[
[A^s,B^t]=\sum_{u=0}^{s-1}\sum_{v=0}^{t-1}A^uB^v[A,B]B^{t-1-v}A^{s-1-u},
\]
which expresses every \([f(S)^*,g(S)]\) as a finite sum of terms \(U_\nu[S_\nu^*,S_{j_\nu}]V_\nu\) with bounded factors. This completes the proof of Theorem~\ref{thm:scalar}.
\hfill$\Box$

We now extend the preceding estimate from principal ideals to arbitrary ideals satisfying the same boundary condition.
\begin{cor}\label{prop:scalarideals}
Suppose a nonzero ideal \(I\subset \mathbb C[z,w]\) satisfies \(Z(I)\cap\left(\partial\mathbb D^2\setminus\mathbb T^2\right)=\emptyset\). Then the coordinate compressions \((S_1,S_2)\) of $(M_z,M_w)$ on \(H^2(\mathbb D^2)\ominus[I]\) satisfy
\[
\Delta_{S_i^*},\Delta_{S_i},[S_i^*,S_j]\in\mathcal{S}_{1,\infty}.
\]
\end{cor}

\begin{proof}
Since \(\mathbb C[z,w]\) is Noetherian, \(I\) is finitely generated. By \cite[Proof of Theorem 4.6]{GuoYang2004}, there exists a polynomial \(q\) such that \([I]\subset [q]\) and  \([q]\ominus [I]\) is finite-dimensional. Since $I$ is nonzero, $q\not=0$.  If $q$ has no zeros in $\mathbb D^2$, then $[I]^\perp$ is of finite dimension, which is obvious to be essentially normal. Otherwise, we may replace \(q\) by its contracted part $q_1$ and $[q]=[q_1]$.  It is easy to verify that $q_1$ is a distinguished polynomial.
By Theorem \ref{estimateSingular-defects}, the corollary is proved.
\end{proof}

\section{Vector-valued Arveson-Douglas Conjecture on the bidisk}\label{sec:vector}
The present section is devoted to proving Theorem \ref{thm:vector}, which serves as the vector-valued Arveson-Douglas Conjecture on the bidisk. To do this, we need some notations.  For $N\in\mathbb N$, considering $H^2(\mathbb D^2)\otimes \mathbb C^N$, for convenience write 
\[
Z_1=M_z\otimes I_N,\qquad Z_2=M_w\otimes I_N.
\]
For a finite set of column vectors \( F=\{F_j\in \mathbb C[z,w]\otimes \mathbb C^N;\,j=1,\cdots,s\}\),  \(\M=[ F]\) is the submodule generated by $ F$. 
For \(J=\{j_1,\dots,j_N\}\subset\{1,\dots,s\}\), define
\[
{\delta_J}=\det(F_{j_1},\dots,F_{j_N}),\]
and $I_F$ is the ideal of $\mathbb C[z,w]$ generated by $\{\delta_J:|J|=N\}$, that is 
$$
I_F=(\delta_J:|J|=N)\subset \mathbb C[z,w].
$$
It follows that, if $\mathcal I$  is a distinguished algebraic submodule of $\mathbb C[z,w]\otimes \mathbb C^N$, then there is a generating tuple $F=\{F_1,\cdots,F_s\}$  satisfying the full-rank condition on $\partial\mathbb D^2\setminus\mathbb T^2$, that is,
$$
\rank(F_1(\zeta),F_2(\zeta),\cdots,F_s(\zeta))=N,\text{  }\forall \zeta\in\partial\mathbb D^2\setminus\mathbb T^2,
$$
which is equivalent to \(Z(I_F)\cap\left(\partial\mathbb D^2\setminus\mathbb T^2\right)=\emptyset\), i.e. $I_F$ is a distinguished ideal of $\mathbb C[z,w]$. It also ensures \(s\ge N\) and \(I_F\neq(0)\). 
 Fix \(J\) and arrange these columns into a square matrix \(F_J\). 
The identity $$F_J\adj(F_J)=\delta_JI_N$$ shows that for each standard basis vector \(e_k\in\C^N\), there are polynomials \(c_{1k},\dots,c_{Nk}\) such that
\[
\delta_Je_k=\sum_{l=1}^Nc_{lk}F_{j_l}.
\]
Therefore
\[
I_F\mathbb C[z,w]\otimes\mathbb C^N\subset\sum_{j=1}^s\mathbb C[z,w] F_j,
\]
and hence 
\begin{eqnarray}\label{def:P_F}
\mathcal{P}_{F}:=[I_F]\otimes\C^N\subset\M.
\end{eqnarray}
 Therefore \(\mathcal{P}_{F}^\perp=(H^2(\mathbb D^2)\ominus[I_F])\otimes\C^N\). By Corollary~\ref{prop:scalarideals} and  (\ref{singular-value}), we have
 \begin{lem}\label{lem:fullrank-submodule} Let $\mathcal I$ be a distinguished algebraic submodule of $\mathbb C[z,w]\otimes\mathbb C^N$. Let $F=\{F_1,\cdots, F_s\}$ be a generating tuple such that $I_F$ satisfies the full-rank condition on $\partial\mathbb D^2\setminus \mathbb T^2$. Let $\mathcal{P}_{F}$ be defined in (\ref{def:P_F}). Considering the quotient module $\mathcal{P}_F^\perp$, we have
\[
\Delta_{S_{i,\mathcal P_F^\perp}^*},\Delta_{S_{i,\mathcal P_F^\perp}}\in\mathcal{S}_{1,\infty},
\]
where  $S_{i,\mathcal P_F^\perp}=P_{\mathcal P_F^\perp}Z_i|_{\mathcal P_F^\perp}$. 
   
 \end{lem}
 \begin{rem}
 It can be verified that $\mathcal I$ satisfies the full-rank condition on $\partial \mathbb D^2\setminus \mathbb T^2$ if and only if there is a generating tuple $F=\{F_1,\cdots,F_s\}$ such that $I_F$ is a distinguished ideal of $\mathbb C[z,w]$.
 \end{rem}
 
 By (\ref{def:P_F}), $\mathcal{P}_{F}\subset\M$, set
\[
\mathcal{E}=\M\ominus\mathcal{P}_{F} \text{ and }\Q=\M^\perp,
\]
then
$
 {\mathcal P_{F}}^\perp=\mathcal{E}\oplus\Q.
$
The space \(\mathcal{E}\) is invariant for $S_{i,\mathcal P_F^\perp}$. Indeed, for \(x\in\mathcal{E}\) and \(y\in\Q\), since \(Z_i x\in\M\),  $$\ip{S_{i,\mathcal P_F^\perp}x}{y}=\ip{Z_ix}{y}=0.$$ Hence
\begin{eqnarray}\label{eq:S_i-decompose}
S_{i,\mathcal P_F^\perp}=\begin{pmatrix}T_i&X_i\\0&S_i\end{pmatrix}\quad\text{on }\mathcal{E}\oplus\Q,\quad T_i=S_{i,\mathcal P_F^\perp}|_{\mathcal{E}}.
\end{eqnarray}

\begin{lem}\label{lem:adjkernel}Let $\mathcal I$ be a distinguished algebraic submodule of $\mathbb C[z,w]\otimes \mathbb C^N$, then
\[
\dim\ker T_i^*<\infty,\quad i=1,2,
\]
where $T_i$ is defined in (\ref{eq:S_i-decompose}).
\end{lem}

\begin{proof} 
Choose a generating tuple $F=\{F_1,F_2,\cdots,F_s\}$, such that $I_F$ is a distinguished ideal.
Let \(I_F(0,\cdot)=\{a(0,w):a\in I_F\}\subset\C[w]\). If this ideal were zero, then \((0,\eta)\in Z(I_F)\) for every \(\eta\in\T\), contradicting to the hypothesis that $I_F$ is a distinguished ideal. Thus
\[
d_z=\dim \mathbb C[z,w]/(z,I_F)=\dim\C[w]/I_F(0,\cdot)<\infty.
\]
Choose \(h_1,\dots,h_{d_z}\in \mathbb C[z,w]\) representing a basis of this quotient. Write
\[
\mathcal{W}_z=\M\ominus\overline{Z_1\M+\mathcal{P}_F}\text{ and } P_{\mathcal{W}_z}:\M\to\mathcal{W}_z.
\]
Every \(h\in \mathbb C[z,w]\) can be written as \(h=h_0+zf_1+f_2\), where \(h_0\in\operatorname{span}\{h_1,\dots,\allowbreak h_{d_z}\}\), \(f_1\in \mathbb C[z,w]\), and \(f_2\in I_F\). Therefore
\[
hF_j=h_0F_j+Z_1(f_1F_j)+f_2F_j.
\]
Notice that \(Z_1(f_1F_j)\in Z_1\M\) and \(f_2F_j\in I_F\mathbb C[z,w]\otimes\mathbb C^N\subset\mathcal{P}_F\), respectively. Hence
\[
P_{\mathcal{W}_z}(hF_j)\in\operatorname{span}\{P_{\mathcal{W}_z}(h_\ell F_j):1\le\ell\le d_z\}.
\]
Obviously, \(\mathrm{span}\big\{hF_j;\,j=1,\cdots,s, h\in\mathbb C[z,w]\big\}\) are dense in \(\M\). There are only \(sd_z\) projected generators in total, so \(\dim\mathcal{W}_z\le sd_z<\infty\). For \(x\in\mathcal{E}\),
\[
T_1^*x=0\iff x\perp Z_1\mathcal{E}.
\]
Moreover,  \(x\perp\mathcal{P}_F\) and \(Z_i\mathcal{P}_F\subset\mathcal{P}_F\). Since \(\M=\mathcal{E}\oplus\mathcal{P}_F\), these conditions are equivalent to \(x\in\M\) and \(x\perp Z_1\M+\mathcal{P}_F\). Therefore \(\ker T_1^*=\mathcal{W}_z\). Since \(\dim\mathcal{W}_z<\infty\), $\dim\ker T_1^*<\infty$. Similarly, $\dim\ker T_2^*<\infty$.
\end{proof}

To prove the vector-valued Arveson-Douglas conjecture on the bidisk, we need the following lemma. 

\begin{lem}\label{lem:transfer}
Let \(V\) be a contraction on \(\Lc=\mathcal{E}\oplus\Q\). Suppose \(\mathcal{E}\) is invariant for \(V\) and
\[
V=\begin{pmatrix}T&X\\0&S\end{pmatrix}.
\]
If
$\Delta_V,\Delta_{V^*}\in\mathcal{S}_{1,\infty}$, and  $\dim\ker T^*<\infty,$
then \(T\) is Fredholm and
\[
\Delta_{T},\Delta_{T^*},\Delta_{S},\Delta_{S^*}\in\mathcal{S}_{1,\infty},  \text{ and } X\in\mathcal{S}_{2,\infty}.
\]
\end{lem}

\begin{proof}
Direct multiplication shows
\begin{eqnarray}\label{eq:matrix-iden1}
\Delta_{V^*}=\begin{pmatrix}I-T^*T&-T^*X\\-X^*T&I-X^*X-S^*S\end{pmatrix},
\end{eqnarray}
and
\begin{eqnarray}\label{eq:matrix-iden}
\Delta_{V}=\begin{pmatrix}I-TT^*-XX^*&-XS^*\\-SX^*&I-SS^*\end{pmatrix}.
\end{eqnarray}
Thus \[\Delta_{T^*}=I-T^*T=P_{\mathcal{E}}\Delta_{V^*}|_{\mathcal{E}}\in\mathcal{S}_{1,\infty}.\] Since $\Delta_{T^*}|_{\ker T}=I_{\ker T},$ we have \begin{eqnarray}\label{dimkerT}\dim\ker T<\infty.\end{eqnarray} 
Next, we claim that $T$ is bounded below on $(\ker T)^\perp$. If \(T\) were not bounded below on \((\ker T)^\perp\), there would exist unit vectors \(x_n\in(\ker T)^\perp\) with \(Tx_n\to0\).  Using the decomposition
\[
x_n = \Delta_{T^*} x_n + T^*T x_n,
\]
we have $T^*T x_n\to 0$. Since $\Delta_{T^*}$ is compact, there is a subsequence $\{x_{n_k}\}\subset \{x_{n}\}$ such that $\{\Delta_{T^*} x_{n_k}\}$ is convergent in norm. Passing to this subsequence, $x_{n_k}\to x$ for some $x$ satisfying $\|x\|=1$, $x\perp\ker T$, and $Tx=0$. This is a contradiction, and the claim is proved. It follows that $\operatorname{ran}T$ is closed. Combined with \eqref{dimkerT} and the hypothesis $\dim\ker T^*<\infty$, $T$ is Fredholm.

Take the polar decomposition \(T=U|T|\). By Lemma~\ref{lem:polar},
\[
\Delta_{T}=U \Delta_{T^*}U^*+P_{\ker T^*}\in\mathcal{S}_{1,\infty}.
\]
The upper-left corner of the identity (\ref{eq:matrix-iden}) implies 
$$XX^*=\Delta_{T}-P_{\mathcal{E}}\Delta_{V}|_{\mathcal{E}}\in\mathcal{S}_{1,\infty}.$$ 
Hence \(X\) is compact and \(s_n(X)^2=s_n(XX^*)\); 
that is, \(X\in\mathcal{S}_{2,\infty}\). 
The lower-right corner of the identity (\ref{eq:matrix-iden}) implies \(\Delta_{S}=P_{\Q}\Delta_V|_{\Q}\in\mathcal{S}_{1,\infty}\). 
The lower-right corner of the identity (\ref{eq:matrix-iden1}) implies $$\Delta_{S^*}=P_{\Q}\Delta_{V^*}|_{\Q}+X^*X\in\mathcal{S}_{1,\infty}.$$ The proof is completed. 
\end{proof}

At the end of this section, we will prove Theorem \ref{thm:vector}.
\vskip2mm

\noindent{\emph{Proof of Theorem \ref{thm:vector}}.} By hypothesis, there exists a finite generating tuple \(\{F_1,\dots,F_s\}\subset\mathbb C[z,w]\otimes\mathbb C^N\) for \(\mathcal M\) such that  $$\rank (F_1(\zeta),\dots,F_s(\zeta))=N\ \forall\, \zeta\in\partial\mathbb D^2\setminus\mathbb T^2.$$
Set \(\mathcal P_F=[I_F]\otimes\mathbb C^N\subset H^2(\mathbb D^2)\otimes\mathbb C^N\). Then \(\mathcal P_F\subset\mathcal M\).
Decompose
\[
\mathcal P_F^\perp=\mathcal E\oplus\mathcal Q,\qquad \mathcal E=\mathcal M\ominus\mathcal P_F,\quad \mathcal Q=\mathcal M^\perp.
\]
Then we can decompose $S_{i, \mathcal P_F^\perp}$ as
\[
S_{i, \mathcal P_F^\perp}=
\begin{pmatrix}
T_i & X_i\\
0 & S_i
\end{pmatrix}
\quad\text{on }\mathcal E\oplus\mathcal Q.
\]
By Lemma~\ref{lem:fullrank-submodule},
\[
\Delta_{S_{i, \mathcal P_F^\perp}^*},\ \Delta_{S_{i, \mathcal P_F^\perp}}\in\mathcal{S}_{1,\infty}.
\]
Lemma~\ref{lem:adjkernel} implies \(\dim\ker T_i^*<\infty\), $i=1,2$.
Applying Lemma~\ref{lem:transfer} to $S_{i, \mathcal P_F^\perp}$, we get
\[
\Delta_{T_i},\ \Delta_{T_i^*},\ \Delta_{S_i},\ \Delta_{S_i^*}\in\mathcal{S}_{1,\infty},\text{ and } X_i\in\mathcal{S}_{2,\infty}.
\]
Relative to the decomposition \(H^2(\mathbb D^2)\otimes\mathbb C^N=\mathcal M\oplus\mathcal Q\), write the isometric multipliers as
\[
Z_i=
\begin{pmatrix}
R_i & G_i\\
0 & S_i
\end{pmatrix}.
\]
Since \(Z_1\) and \(Z_2\) are doubly commuting isometries,
\[
G_i^*G_i=\Delta_{S_i^*}\text{ and } [S_1^*,S_2]=-G_1^*G_2.
\]
From \(\Delta_{S_i^*}\in\mathcal{S}_{1,\infty}\), we have \(G_i\in\mathcal{S}_{2,\infty}\).
Hence
\[
[S_1^*,S_2]\in\mathcal{S}_{1,\infty}.
\]
Taking adjoints yields \([S_2^*,S_1]=[S_1^*,S_2]^*\in\mathcal{S}_{1,\infty}\).
The self‑commutators satisfy
\[
[S_i^*,S_i]=\Delta_{S_i}-\Delta_{S_i^*}\in\mathcal{S}_{1,\infty}.
\]
For arbitrary polynomials \(f,g\in\mathbb C[z,w]\), expand the commutator via the standard identity
\[
[f(S_1,S_2)^*,g(S_1,S_2)]=\sum_{\alpha,\beta,\mu,\nu} U_{\alpha\beta\mu\nu}\,[S_\alpha^*,S_\beta]\,V_{\alpha\beta\mu\nu},
\]
where each \(U_{\alpha\beta\mu\nu},V_{\alpha\beta\mu\nu}\) is a bounded operator.
Since \(\mathcal{S}_{1,\infty}\) is a two‑sided  ideal, each summand belongs to \(\mathcal{S}_{1,\infty}\), so
\[
[f(S_1,S_2)^*,g(S_1,S_2)]\in\mathcal{S}_{1,\infty}.
\]
This completes the proof.
\hfill$\Box$

\section{$K$-homology class of the boundary graph via BDF theory}

In this section, based on bidisk-version of Arveson-Douglas conjecture, by using BDF-theory \cite{BrownDouglasFillmore1977}, we will calculate the $K$-homology element $e_p\in K_{1}(X)$, where $e_p$ is determined by the short exact sequence (\ref{shortexact}).  At first, we list two lemmas on the Kasparov's KK-theory and functoriality of push-forward in $K$-homology.

\begin{lem}\cite{BrownDouglasFillmore1977}\label{K-homology-Calculus}
Let $Y$ be a compact one‑dimensional CW‑complex. Then $C(Y)$ belongs to the bootstrap class, and the canonical pairing map
\[
\Phi\colon K_1(Y)\longrightarrow \operatorname{Hom}_{\mathbb Z}\big(K^1(Y),\mathbb Z\big),\quad
\Phi(\tau)\big([u]\big)=\langle\tau,[u]\rangle
\]
is a group isomorphism.
\end{lem}

\begin{lem}\label{lem:functoriality}
Let $f\colon Y_1\to Y_2$ be a continuous map between compact Hausdorff spaces. For any $\tau\in K_1(Y_1)$, $[\varphi]\in K^1(Y_2)$, we have the projection formula
\[
\langle f_*\tau,[\varphi]\rangle=\langle\tau,f^*[\varphi]\rangle
=\langle\tau,[\varphi\circ f]\rangle.
\]
\end{lem}

 For convenience, we do not distinguish $\sigma_e(\mathcal N)$ from $\sigma_{e}(S_1,S_2)$, where $\mathcal N$ is a quotient module and $(S_1,S_2)$ is the compression of $(M_1,M_2)$ on $\mathcal N$. Now, let $V$ be a distinguished subvariety, and $p$ is a polynomial such that $Z(p)\cap\mathbb D^2=V$. By Theorem \ref{thm:scalar}, $\Q_p=[p]^\perp$ is essentially normal. By \cite[Proposition 5.1]{GuoWangZhao2023}, we have

\begin{prop}\label{prop:essentialspectrum}
Let $p$ be a distinguished polynomial. Then $\sigma_e(\Q_p)=Z(p)\cap\mathbb T^2$.
\end{prop}

Write $X=\sigma_e({\Q_p})=Z(p)\cap\mathbb T^2$. The following lemma is devoted to calculating the Fredholm index of $S_g$ for polynomials $g$ such that $g|_{X}$ vanish nowhere. 

\begin{lem}\label{Fredholm-g-index}Let $p$ be a\ distinguished polynomial. Let \(g\in\mathbb C[z,w]\) be non-vanishing on \(X\).  Then $S_g$ is Fredholm and 
$$
\operatorname{ind}\,S_g=-\sum_{\lambda\in Z(p)\cap Z(g)\cap\mathbb D^2}\dim_{\mathbb C}\mathcal O_\lambda/(p,g),
$$
where $S_g=g(S_1,S_2)$, $\mathcal O_\lambda$ denotes the ring of germs of holomorphic functions at $\lambda$ and $(p,g)=p\mathcal O_\lambda+g\mathcal O_\lambda$.
\end{lem}
\begin{proof} By Proposition \ref{prop:essentialspectrum}, $\sigma_e(\Q_p)=Z(p)\cap\mathbb T^2=X$. By Spectral Mapping Theorem\cite{Curto1981}, $$\sigma_e(S_g)=g(\sigma_e(S_1,S_2))=g(X).$$ Since $g$ vanishes nowhere on $X$, $S_g$ is Fredholm, then $\ran S_g$ is closed. Write $g=g_1 g_2$ with  each algebraic component of $g_1$ intersects with $\mathbb D^2$ and $Z(g_2)\cap\mathbb D^2=\emptyset$. By \cite[Lemma 2.4]{GuoWangZhao2023}, $S_{g_1}$ is injective. Now, we show that $S_{g_2}$ is injective. In fact, by \cite[Theorem~2.1]{DanGuoNi2023}, applied with $n=2$ and $\boldsymbol{\beta}=(-1,-1)$, we have 
$$
[p]=\{ph\in H^2(\mathbb D^2), h \text{ is holomorphic on }\mathbb D^2\}.
$$ 
Let $f\in\ker S_{g_2}$. Then $f\in \Q_p$ and $g_2f\in [p]$. It follows that there is a holomorphic function $h$ on $\mathbb D^2$ such that $g_2f=ph$. Since $g_2$ has no zeros on $\mathbb D^2$, $h/g_2$ is holomorphic on $\mathbb D^2$. Moreover $ph/g_2=f\in H^2(\mathbb D^2)$, then  $f=ph/g_2\in [p]$. Therefore $f=0$. It follows that $S_g=S_{g_1}S_{g_2}$ is injective. 

 For $h\in H^2(\mathbb D^2)$, 
$P_{\mathcal Q_p}(gh)=S_g P_{\Q_p}h$, then
\[
[p]+gH^2(\mathbb D^2)= P_{\mathcal Q_p}^{-1}(\ran S_g),
\]
and hence $[p]+gH^2(\mathbb D^2)$ is closed. 
The orthogonal projection $P_{\mathcal Q_p}$ induces the isomorphism
\[
\operatorname{ran} S_g \cong {P_{\mathcal Q_p}^{-1}(\operatorname{ran}S_g)}\Big/{\ker P_{\mathcal Q_p}}
={([p]+gH^2)}\big/{[p]}.
\]
Therefore
\[
\operatorname{coker} S_g \,\cong\, H^2(\mathbb D^2)/[p,g].
\]
By the hypotheses  $Z(p)\cap Z(g)\cap\partial\mathbb D^2=\emptyset$,  $Z(p)\cap Z(g)\cap\mathbb D^2$ is a finite set. It follows from \cite[Theorem 3.1 (V)]{Guo1999} that
\[
 \operatorname{ind}\,S_g=-\dim\coker S_g
 =-\sum_{\lambda\in Z(p,g)\cap\D^2}
 \dim_\C\mathcal O_\lambda/(p,g).
\]

\end{proof}

To simplify the notation, write $\mathcal A_p=C^*(\Q_p)$, the $C^*$-algebra generated by $\{I_{\Q_p},S_1,S_2\}\cup \mathcal K$. By BDF theory we have the following short exact sequence
\begin{eqnarray}\label{shortexactsequ1}
0\to\mathcal{K}\hookrightarrow \mathcal A_p\to C(X)\to 0.
 \end{eqnarray}
 By \cite[Lemma 2.4 and Theorem 5.2]{GuoWangZhao2023}, we have
\begin{prop}\label{non-splitting}
Let $p$ be a nonconstant distinguished polynomial. Then the short exact sequence (\ref{shortexactsequ1}) is not splitting. 
\end{prop}
It follows that  the short exact sequence \eqref{shortexactsequ1} determines a nontrivial element $e_{p}$ in the extension group $Ext(X):=Ext(X,\mathcal K)$. It will be seen that $X$ is a one-dimensional CW-complex, by Lemma \ref{K-homology-Calculus}, $Ext(X)\cong K_1(X)$, and hence $e_p$ can be seen as an element in $K_1(X)$. Define the index pairing $\partial_p: K^1(X)\to \mathbb Z$   via the Kasparov $KK$-pairing
\begin{eqnarray}\label{index-pairing}
\partial_p[u]:=\langle e_p,[u]\rangle,
\text{ for } [u]\in K^1(X).
\end{eqnarray}
Then for any $[u]\in K^1(X)$, $\partial_p[u]=\mathrm{ind} A_u$, where $A_u$ is a lift of $u$ inside $\mathcal A_{p}$. 

 Write the prime factorization 
\begin{eqnarray}\label{p-decompose}
p=c_0\prod\limits_{k=1}^t p_k^{m_k},\quad c_0\not=0,\,m_k\geq 1,
\end{eqnarray}
where $p_k$ is irreducible and contracted. For each irreducible factor $p_k$, let 
\begin{eqnarray}\label{eq-nu-k}
\nu_k: \Sigma_k\to\overline{Z(p_k)\cap\mathbb D^2}
\end{eqnarray}
be its normalization. According to \cite[Proof of Lemma 1.2]{AglerMcCarthy2005}, $\Sigma_k$ is a compact bordered Riemann surface whose boundary 
$$
\partial\Sigma_k=\coprod_{j=1}^{\ell_k}\Gamma_{k,j}
$$
is a disjoint union of circles $\Gamma_{k,j}\cong\mathbb T$. The map $\nu_k$ pushes each boundary circle $\Gamma_{k,j}$ forward into $X$. Define $\nu: \coprod_{k}\partial\Sigma_k\to X$ by  $\nu(x)=\nu_k(x)$ for $x\in\partial\Sigma_k$. The space $X$ is a compact 1-dimensional $\mathrm{CW}$-complex (finite graph). For $x\in X$, write $$r_x=\#\nu^{-1}(x).$$ 
As usual, we write $b_i(X)$ for the $i$-th Betti number of the space $X$, i.e., 
$$
b_0(X)=\#\{X_i; X_i \text{ is a connected component of } X\},
$$
and 
$$
b_1(X)=\rank_{\mathbb Z} H_1(X;\mathbb Z).
$$
For simplicity, write \begin{eqnarray}c=b_0(X)\text{ and }b=b_1(X).\end{eqnarray} 

Let \(C=Z(p_1\cdots p_t)\) be the reduced curve, and let \(Y=\coprod_{k=1}^t\partial\Sigma_k\). As in \cite[proof of Lemma 1.2]{AglerMcCarthy2005}, the normalization is one-to-one over the smooth locus of \(C\) and has finite fibers over its singular points. Since \(C\) has only finitely many singular points, only finitely many fibers of the boundary map \(\nu:Y\to X\) contain more than one point. Moreover, \(\nu\) is a continuous surjection from a compact space onto a Hausdorff space. Thus \(X\) is the quotient of \(Y\) obtained by identifying the points in each such fiber. Choose a finite CW structure on \(Y\) in which all points of these fibers are vertices. Identifying the \(r_x\) vertices over \(x\) reduces the number of vertices by \(r_x-1\) and leaves the number of edges unchanged. Since \(Y\) is a disjoint union of circles, \(\chi(Y)=0\), and hence \(\chi(X)=-\sum_{x\in X}(r_x-1)\). By \cite[Theorem 2.44]{Hatcher2002}, \(\chi(X)=b_0(X)-b_1(X)=c-b\). Therefore,  
\begin{eqnarray}
b=c+\sum_{x\in X}(r_x-1).
\end{eqnarray}
Let $\beta_{k,j}\in K_1(\Gamma_{k,j})$ denote
the Toeplitz generator with sign convention;
$$
\langle\beta_{k,j},[v]\rangle
=-\operatorname{wind}_{\Gamma_{k,j}}(v),
\quad\text{ for } v\in C(\Gamma_{k,j},\mathbb T).
$$ 
The following theorem is the main result in this section.

\begin{thm}\label{thm:main-k-homology}
With the notation above,
\begin{equation}\label{eq:main-groups}
 K_0(X)\cong\mathbb Z^c,\quad K_1(X)\cong\mathbb Z^b.
\end{equation}
Moreover, the class $e_p$ defined by \eqref{shortexactsequ1} is
\begin{equation}\label{eq:main-class}
 e_p=\sum_{k=1}^t m_k\sum_{j=1}^{\ell_k}
 (\nu_k|_{\Gamma_{k,j}})_*\beta_{k,j}.
\end{equation}
\end{thm}

The characterization (\ref{eq:main-groups}) follows from standard argument of homology theory of finite graph. To obtain (\ref{eq:main-class}), we need some preparations. 

\begin{rem}
Given the boundary component $\Gamma_{k,j}\subset\partial\Sigma_{k}$,
$\nu_k|_{\Gamma_{k,j}}\colon \Gamma_{k,j}\to X$ denotes the restriction of the normalization map
to this abstract boundary circle.
The notation $(\nu_k|_{\Gamma_{k,j}})_*\beta_{k,j}$ stands for the \emph{push‑forward}
${(\nu_k|_{\Gamma_{k,j}})}_*\beta_{k,j}\in K_1(X)$ of the Toeplitz generator $\beta_{k,j}\in K_1(\Gamma_{k,j})$
under the continuous map $\nu_k|_{\Gamma_{k,j}}$. Then
\[
\big\langle (\nu_k|_{\Gamma_{k,j}})_*\beta_{k,j},[u]\big\rangle
=-\operatorname{wind}_{\Gamma_{k,j}}(u\circ\nu_k),
\qquad [u]\in K^1(X).
\]
\end{rem}

\begin{prop}\label{prop:index-pairing}
For every continuous map $u\colon X\to \mathbb T$,
\begin{equation}\label{eq:pairing-formula}
\partial_p[u]
=-\sum_{k=1}^t m_k\sum_{j=1}^{\ell_k}
\operatorname{wind}_{\Gamma_{k,j}}(u\circ \nu_k).
\end{equation}
\end{prop}

\begin{proof}
Let $g\in\mathbb{C}[z,w]$ be a polynomial which vanishes nowhere on $X$.
By Lemma \ref{Fredholm-g-index}, the operator $S_g=g(S_1,S_2)$ is injective Fredholm, and
\begin{eqnarray*}
\operatorname{ind} S_g
&=&-\sum_{\lambda\in Z(p,g)\cap\mathbb D^2} \dim_{\mathbb C}\mathcal O_\lambda/(p,g)\\
&=&-\sum_{k=1}^t m_k\sum_{j=1}^{\ell_k}\operatorname{wind}_{\Gamma_{k,j}}(g\circ\nu_k),
\end{eqnarray*}
where  the second equality is from \cite[Page 93, Proposition 2]{Fulton2008}, the additivity of winding numbers and Cauchy’s argument principle.
Since $S_g$ is a lift of $g|_{X}$, 
\[
\partial_p\bigl[g|_{X}\bigr]=\operatorname{ind} S_g.
\]
Now let $u\colon X\to\mathbb T$ be continuous.
Since $X\subset\mathbb T^2$ is compact, Laurent polynomials restricted to $X$ separate points.
By the Stone--Weierstrass theorem, there exists a Laurent polynomial $l$ with $\|l-u\|_{C(X)}<1$.
Then $l$ is invertible on $X$ and homotopic to $u$ through invertible functions, hence $[u]=[l]$ in $K^1(X)$.
Choose integers $A,B\ge 0$ such that $g(z,w)=z^A w^B l(z,w)$ is a polynomial. In $K^1(X)$,
\[
[u]=\bigl[g|_{X}\bigr]-A\bigl[z|_{X}\bigr]-B\bigl[w|_{X}\bigr].
\]
Since $\partial_p\colon K^1(X)\to\mathbb Z$ is a group homomorphism and winding number is additive, we have
\[
\partial_p[u]
=-\sum_{k=1}^t m_k\sum_{j=1}^{\ell_k}\operatorname{wind}_{\Gamma_{k,j}}(u\circ\nu_k).
\]
This finishes the proof.
\end{proof}

At last, we are ready to prove Theorem \ref{thm:main-k-homology}.

\begin{proof}[Proof of Theorem \ref{thm:main-k-homology}.]
Recall that $\beta_{k,j}\in K_1(\Gamma_{k,j})$ denotes the Toeplitz generator satisfying
\[
\langle\beta_{k,j},[u\circ\nu_k]\rangle
=-\operatorname{wind}_{\Gamma_{k,j}}(u\circ\nu_k),
\quad [u]\in K^1(X).
\]
Define the candidate $K$-homology class
\[
e_p'=\sum_{k=1}^t m_k\sum_{j=1}^{\ell_k}\bigl(\nu_k|_{\Gamma_{k,j}}\bigr)_*\beta_{k,j}\;\in K_1(X).
\]
Take arbitrary $[u]\in K^1(X)$. By Lemma \ref{lem:functoriality},
\[
\Big\langle \bigl(\nu_k|_{\Gamma_{k,j}}\bigr)_*\beta_{k,j},\,[u]\Big\rangle
=\Big\langle \beta_{k,j},\; \bigl(\nu_k|_{\Gamma_{k,j}}\bigr)^*[u] \Big\rangle
=\big\langle\beta_{k,j},\,[u\circ\nu_k]\big\rangle.
\]
By the sign convention for $\beta_{k,j}$,
\[
\big\langle\beta_{k,j},\,[u\circ\nu_k]\big\rangle
=-\operatorname{wind}_{\Gamma_{k,j}}(u\circ\nu_k).
\]
Linearity of the index pairing yields
\[
\langle e_p',[u]\rangle
=\sum_{k=1}^t\sum_{j=1}^{\ell_k} m_k \Big\langle\bigl(\nu_k|_{\Gamma_{k,j}}\bigr)_*\beta_{k,j},[u]\Big\rangle
=-\sum_{k=1}^t m_k\sum_{j=1}^{\ell_k}\operatorname{wind}_{\Gamma_{k,j}}(u\circ\nu_k).
\]
From Proposition~\ref{prop:index-pairing}, the extension class $e_p\in K_1(X)$ satisfies for any $[u]\in K^1(X)$,
\[
\langle e_p,[u]\rangle=\partial_p[u]
=-\sum_{k=1}^t m_k\sum_{j=1}^{\ell_k}\operatorname{wind}_{\Gamma_{k,j}}(u\circ\nu_k).
\]
Thus for every $[u]\in K^1(X)$, $$\langle e_p,[u]\rangle=\langle e_p',[u]\rangle.$$
Since $X$ is a compact one‑dimensional CW‑complex, by Lemma \ref{K-homology-Calculus}, 
\[
\Phi\colon K_1(X)\xrightarrow{\cong}\operatorname{Hom}_{\mathbb Z}\big(K^1(X),\mathbb Z\big)
\]
is bijective, and hence $e_p=e_p'$.
Therefore
\begin{equation*}
 e_p=\sum_{k=1}^t m_k\sum_{j=1}^{\ell_k}
 (\nu_k|_{\Gamma_{k,j}})_*\beta_{k,j}.
\end{equation*}
\end{proof}

\end{document}